%% file: article.tex
\pdfoutput=1
\documentclass[11pt,letterpaper]{article}

\usepackage[T1]{fontenc}
\usepackage[utf8]{inputenc}
\usepackage[american]{babel}
\usepackage{lmodern}
\usepackage{microtype}
\usepackage[margin=1in]{geometry}

\usepackage{amsmath,amssymb,amsthm,mathtools}
\usepackage{graphicx}
\usepackage{pgf}
\usepackage[font=small,labelsep=period]{caption}
\usepackage{enumitem}
\usepackage{algorithm}
\usepackage{algorithmic}
\usepackage{cite}
\usepackage{url}
\usepackage[colorlinks=true,linkcolor=blue!60!black,citecolor=blue!60!black,urlcolor=blue!60!black]{hyperref}

\numberwithin{equation}{section}

\newtheorem{theorem}{Theorem}[section]
\newtheorem{lemma}[theorem]{Lemma}
\newtheorem{proposition}[theorem]{Proposition}
\newtheorem{corollary}[theorem]{Corollary}
\theoremstyle{definition}
\newtheorem{definition}[theorem]{Definition}
\newtheorem{example}[theorem]{Example}
\theoremstyle{remark}
\newtheorem{remark}[theorem]{Remark}

\DeclareMathOperator{\dist}{dist}
\DeclareMathOperator*{\argmin}{arg\,min}

\title{Frank--Wolfe Method for Optimization Problems Under Generalized $(H_0, H_1)$-Smoothness}
\author{%
    G.\,A.~Denisov\thanks{Moscow Institute of Physics and Technology (MIPT), Moscow, Russia; Innopolis University, Innopolis, Russia.}%
    \and
    F.\,S.~Stonyakin\thanks{Moscow Institute of Physics and Technology (MIPT), Moscow, Russia; Innopolis University, Innopolis, Russia; V.\,I.~Vernadsky Crimean Federal University, Simferopol, Russia.}%
}
\date{}

\begin{document}
\maketitle

\begin{abstract}
We study the conditional gradient (Frank--Wolfe) method for minimizing generalized non-uniformly smooth functions over compact convex sets, where the spectral norm of the Hessian is bounded by an affine function of the objective residual. Because this bound depends on the unknown optimal value, projection-free methods must estimate the residual without knowing the minimum. For convex and quasar-convex objectives, the residual is bounded above by a scalar multiple of the Frank--Wolfe duality gap. Placing this gap bound in the step-size denominator removes the optimal value from the algorithm, keeps each iterate inside the local displacement radius required by the quadratic upper bound of Vaswani, Sun, and Babanezhad (2026), and gives a short step size without an extra exponential factor. Separating fractional steps into a large-gap regime and a small-gap regime (alongside full steps) yields global linear convergence for quasar-convex objectives regardless of convexity: in the large-gap regime from the set diameter alone, and in the small-gap regime either on strongly convex sets with a positive gradient lower bound at a boundary optimum, via the Levitin--Polyak inequality, or on general compact convex sets at an interior optimum under the Polyak--\L{}ojasiewicz condition (including strongly quasar-convex functions). We also extend the method to general nonconvex objectives under gap-dependent smoothness, where the Hessian norm is bounded by an affine function of the duality gap. Capping the step length by the set diameter gives a local quadratic upper bound without an exponential factor and an inverse square-root rate for the minimum duality gap, with the gap-dependent coefficient entering only an inverse-iteration term. Experiments on unregularized and regularized logistic regression compare the uncapped and capped step sizes and match the theoretical rates.
\end{abstract}



\section{Introduction}\label{sec:intro}

We consider the constrained minimization problem
\begin{equation}\label{eq:prob_def}
    \min_{x \in Q} f(x),
\end{equation}
where $Q \subset \mathbb{R}^n$ is a compact convex set of diameter $D := \max_{x, y \in Q} \|x - y\|$ and $f\colon Q \to \mathbb{R}$ is twice continuously differentiable with minimum value $f^* := \min_{x \in Q} f(x) = f(x^*)$ attained at some $x^* \in Q$. Throughout, $\langle \cdot, \cdot \rangle$ denotes the Euclidean inner product and $\|\cdot\|$ denotes the $\ell_2$-norm for vectors and the spectral norm for matrices. When linear minimization over $Q$ is substantially cheaper than Euclidean projection onto $Q$, the conditional gradient (Frank--Wolfe) method~\cite{frankwolfe:1956, polyak_levitin:1966, jaggi:2013, bomze:2021} is a standard projection-free method for~\eqref{eq:prob_def}. Under classical $L$-smoothness, it converges linearly in two well-known situations: when $Q$ is strongly convex and $\|\nabla f(x)\|$ is bounded away from zero on $Q$~\cite{polyak_levitin:1966, garber_hazan:2015}, or when $x^*$ lies in the interior of $Q$ and $f$ is strongly convex or satisfies a gradient domination condition~\cite{guelat_marcotte:1986, lacoste_jaggi:2015}.

Standard first-order analyses assume a uniform Hessian bound $\|\nabla^2 f(x)\| \le L$. To handle objectives whose curvature grows away from the optimum, Zhang et al.~\cite{zhang:2020} introduced $(L_0, L_1)$-smoothness, $\|\nabla^2 f(x)\| \le L_0 + L_1 \|\nabla f(x)\|$, which has since been studied for both unconstrained and projection-free methods~\cite{li:2023, gorbunov:2025, vyguzov:2026, denisov:2026}. Yet the $(L_0, L_1)$-smooth class is not closed under finite sums or affine variable changes, and the gradient norm $\|\nabla f(x^k)\|$ can vary non-monotonically along a descent trajectory~\cite{alimisis:2025, liu:2025}.

Because of these limitations, recent work~\cite{alimisis:2025, liu:2025, vaswani:2026, lobanov:2026} has turned to generalized $(H_0, H_1)$-smoothness, where the Hessian norm is bounded by an affine function of the objective residual $f(x) - f^*$ (or of $f(x)$ itself). Every lower-bounded $(L_0, L_1)$-smooth function satisfies this condition, and the class is closed under finite sums and affine reparameterizations~\cite{alimisis:2025, liu:2025}; we review concrete machine learning examples in Section~\ref{sec:setup}. Along any descent sequence, $f(x^k) - f^*$ decreases monotonically, so the local curvature bound tightens over the course of optimization and produces a step-size warm-up~\cite{alimisis:2025, liu:2025}. Under this curvature condition combined with gradient domination (Polyak--\L{}ojasiewicz) inequalities, Vaswani, Sun, and Babanezhad~\cite{vaswani:2026} analyzed steepest descent, RMSProp, and Adam, while Lobanov~\cite{lobanov:2026} studied accelerated full-gradient and coordinate methods.

Adapting the Frank--Wolfe method from $(L_0, L_1)$-smoothness to $(H_0, H_1)$-smoothness raises two difficulties. Unlike $\|\nabla f(x^k)\|$, the residual $f(x^k) - f^*$ depends on the unknown optimal value $f^*$, a difficulty familiar from Polyak step sizes~\cite{polyak:1969, hazan_kakade:2019, loizou:2021, orvieto:2022}. In addition, the $(L_0, L_1)$-smooth Frank--Wolfe analysis on strongly convex sets~\cite{vyguzov:2026} relies on the Levitin--Polyak bound on $\|d^k\|^2$, whose denominator contains $\|\nabla f(x^k)\|$ and cancels the gradient norm in the step size; under $(H_0, H_1)$-smoothness, the curvature bound involves $f(x^k) - f^*$ instead.

For convex (and more generally $\gamma$-quasar-convex~\cite{hinder:2020, khademi:2026}) objectives, both difficulties can be resolved through the upper bound $f(x^k) - f^* \le \gamma^{-1} G_k$, where $G_k$ is the Frank--Wolfe duality gap. Placing $\gamma^{-1} G_k$ in the denominator of the curvature estimate eliminates $f^*$, and minimizing the local quadratic upper bound of~\cite[Lemma~7]{vaswani:2026} yields a short step size without the factor $e$ that automatically satisfies the required displacement bound. We focus on the linear-convergence regime because obtaining a linear rate for $\gamma$-quasar-convex objectives regardless of convexity is the purpose of this short step size, whereas open-loop schedules such as $2/(k+2)$ give only sublinear convergence. The fractional steps ($h_k < 1$) split cleanly into two gap regimes separated by the threshold $G_k = \gamma H_0 / H_1$ (alongside full steps $h_k = 1$, which contract the objective by at least $G_k / 2$ per iteration):
\begin{itemize}
    \item \emph{Large-gap regime} ($T_1$, fractional steps with $G_k \ge \gamma H_0 / H_1$, i.e., $\gamma^{-1} H_1 G_k \ge H_0$): the gap $G_k$ cancels between the numerator and denominator of the descent bound using only $\|d^k\| \le D$; $\gamma$-quasar-convexity then gives linear convergence of the objective residual without convexity of $f$ or strong convexity of $Q$.
    \item \emph{Small-gap regime} ($T_2$, fractional steps with $G_k < \gamma H_0 / H_1$, i.e., $H_0 > \gamma^{-1} H_1 G_k$): the constant term $H_0$ controls the local curvature, and we obtain linear convergence in two settings: on a $\lambda$-strongly convex set $Q$ when $\|\nabla f(x)\| \ge c > 0$ (boundary optimum), via the Levitin--Polyak scaling inequality; and on any compact convex set $Q$ when an optimum $x^*$ lies in the interior of $Q$ and $f$ satisfies the $\mu$-Polyak--\L{}ojasiewicz (PL) condition~\cite{polyak:1963, lojasiewicz:1963, karimi:2016} (including strongly quasar-convex objectives~\cite{hermant:2024, ahookhosh:2026, khademi:2026}), even though $\nabla f(x^*) = 0$.
\end{itemize}
Full steps ($T_3$, $h_k = 1$) decrease the objective by at least $G_k / 2$ per iteration and therefore achieve the largest contraction factor $\gamma / 2$.

For general nonconvex objectives without quasar-convexity, the bound $f(x^k) - f^* \le \gamma^{-1} G_k$ no longer holds, so the residual-based quadratic upper bound of~\cite[Lemma~7]{vaswani:2026} cannot be applied directly, and the standard stationarity measure for the constrained problem~\eqref{eq:prob_def} is the Frank--Wolfe duality gap $G(x)$ itself~\cite{lacoste:2016}. In Section~\ref{sec:nonconvex}, we introduce \emph{gap-dependent $(H_0, H_1)$-smoothness}, $\|\nabla^2 f(x)\| \le H_0 + H_1 G(x)$, which covers all convex and $\gamma$-quasar-convex $(H_0, H_1)$-smooth functions as well as nonconvex objectives whose curvature grows away from stationary points. We prove a separate local quadratic upper bound along descent directions whenever $H_1 D \|y - x\| \le 1$, without an exponential factor $e$, and add the displacement cap $1 / (H_1 D \|d^k\|)$ to the short step size~\eqref{eq:step_size_gap_explicit} (taken at $\gamma = 1$) so that this local radius requirement holds at every iteration. The resulting algorithm guarantees monotone objective decrease and an $O(1/\sqrt{N})$ rate for $\min_{0 \le k < N} G(x^k)$, along with an a posteriori trajectory-based bound. Compared with the classical $L$-smooth nonconvex bound of~\cite{lacoste:2016}, this analysis replaces the global Lipschitz constant $L$ by $H_0$ in the leading $O(1/\sqrt{N})$ term, while $H_1$ enters only an $O(1/N)$ term; when $H_0 = 0$ or $H_0$ is small relative to $L$, the resulting bound is sharper and improves to $O(1/N)$ at $H_0 = 0$.

We test both step-size rules numerically in Section~\ref{sec:experiments} on unregularized and $\ell_2$-regularized logistic regression over the unit Euclidean ball.

\section{Problem Setup and \texorpdfstring{$(H_0, H_1)$}{(H0, H1)}-Smooth Functions}\label{sec:setup}

We begin by recalling the geometric and functional assumptions used in our analysis.

\begin{definition}[Strongly convex set~\cite{polyak_levitin:1966, garber_hazan:2015}]\label{def:strongly_convex_set}
    A compact convex set $Q \subset \mathbb{R}^n$ is $\lambda$-strongly convex ($\lambda > 0$) if for any $x, y \in Q$, every vector $z \in \mathbb{R}^n$ satisfying
    \begin{equation}\label{eq:strongly_convex_set_def}
        \left\|z - \frac{x + y}{2}\right\| \le \lambda \|x - y\|^2
    \end{equation}
    belongs to $Q$.
\end{definition}

Euclidean balls, ellipsoids, and $\ell_p$-balls for $p \in (1, 2]$ are strongly convex~\cite{polyak_levitin:1966, garber_hazan:2015}; in particular, a Euclidean ball of radius $R > 0$ has diameter $D = 2R$ and is strongly convex with parameter $\lambda$ inversely proportional to $R$~\cite{polyak_levitin:1966}.

\begin{definition}[Quasar-convexity~\cite{hinder:2020, khademi:2026}]\label{def:quasar_convex}
    A differentiable function $f\colon Q \to \mathbb{R}$ is $\gamma$-quasar-convex on $Q$ ($\gamma \in (0, 1]$) with respect to a global minimizer $x^* \in \argmin_{x \in Q} f(x)$ if for all $x \in Q$,
    \begin{equation}\label{eq:quasar_convex_def}
        f(x) - f^* \le \frac{1}{\gamma} \langle \nabla f(x), x - x^* \rangle.
    \end{equation}
\end{definition}

For $\gamma = 1$, inequality~\eqref{eq:quasar_convex_def} holds for every differentiable convex function (and more generally for star-convex functions). For $\gamma \in (0, 1)$, it covers nonconvex functions whose directional derivatives along rays from $x^*$ remain properly aligned~\cite{hinder:2020, khademi:2026}; a systematic taxonomy of quasar-convexity and its relations to other generalized convexity classes is given in~\cite{khademi:2026}.

\begin{definition}[Polyak--\L{}ojasiewicz condition~\cite{polyak:1963, lojasiewicz:1963, karimi:2016}]\label{def:pl_condition}
    A differentiable function $f\colon Q \to \mathbb{R}$ satisfies the $\mu$-Polyak--\L{}ojasiewicz ($\mu$-PL) condition on $Q$ ($\mu > 0$) if for all $x \in Q$,
    \begin{equation}\label{eq:pl_def}
        \frac{1}{2}\|\nabla f(x)\|^2 \ge \mu \big(f(x) - f^*\big).
    \end{equation}
\end{definition}

Every $\mu$-strongly convex function satisfies~\eqref{eq:pl_def}, as do many non-strongly-convex and nonconvex objectives such as compositions of a strongly convex function with a linear map~\cite{karimi:2016}. Condition~\eqref{eq:pl_def} implies that every stationary point in $Q$ is a global minimizer.

\begin{definition}[Generalized $(H_0, H_1)$-smoothness~\cite{alimisis:2025, liu:2025, vaswani:2026}]\label{def:H0H1_smoothness}
    A twice continuously differentiable function $f\colon Q \to \mathbb{R}$ is $(H_0, H_1)$-smooth on $Q$ ($H_0, H_1 \ge 0$) if for all $x \in Q$,
    \begin{equation}\label{eq:H0H1_def}
        \|\nabla^2 f(x)\| \le H_0 + H_1 \big(f(x) - f^*\big).
    \end{equation}
\end{definition}

If $f$ satisfies $\|\nabla^2 f(x)\| \le H_0^{\mathrm{unc}} + H_1 (f(x) - f_{\inf})$ on $\mathbb{R}^n$ with $f_{\inf} := \inf_{x \in \mathbb{R}^n} f(x) \le f^*$, then~\eqref{eq:H0H1_def} holds on $Q$ with $H_0 = H_0^{\mathrm{unc}} + H_1 (f^* - f_{\inf})$.

\begin{example}[Logistic regression]\label{ex:logreg}
    Consider the ($\ell_2$-regularized) empirical logistic regression risk
    \begin{equation}\label{eq:logreg_example}
        f(x) = \frac{1}{m} \sum_{i=1}^m \varphi_i(x) + \frac{\mu}{2}\|x\|^2, \qquad \varphi_i(x) = \ln\!\left(1 + e^{-y_i \langle a_i, x \rangle}\right),
    \end{equation}
    with feature vectors $a_i \in \mathbb{R}^n$, labels $y_i \in \{-1, 1\}$, data matrix $A = (a_1, \dots, a_m)^\top \in \mathbb{R}^{m \times n}$, and regularization parameter $\mu \ge 0$. Set $p_i(x) := (1 + e^{y_i \langle a_i, x \rangle})^{-1} \in (0, 1)$. Because $\varphi_i(x) = -\ln(1 - p_i(x)) \ge p_i(x) \ge p_i(x)(1 - p_i(x))$ and $\nabla^2 \varphi_i(x) = p_i(x)(1 - p_i(x)) a_i a_i^\top$, each term satisfies $\|\nabla^2 \varphi_i(x)\| \le \|a_i\|^2 \varphi_i(x)$, so
    \[
        \|\nabla^2 f(x)\| \le \mu + \Big(\max_{1 \le i \le m} \|a_i\|^2\Big) \frac{1}{m}\sum_{i=1}^m \varphi_i(x) \le \mu + \Big(\max_{1 \le i \le m} \|a_i\|^2\Big) f(x),
    \]
    alongside the uniform Hessian bound $\|\nabla^2 f(x)\| \le L := \frac{\|A\|^2}{4m} + \mu$ (see also~\cite{vaswani:2026}). Writing $f(x) = f^* + (f(x) - f^*)$ shows that~\eqref{eq:logreg_example} satisfies~\eqref{eq:H0H1_def} on any compact convex set $Q$ with $H_0 = \mu + (\max_{1 \le i \le m} \|a_i\|^2) f^*$ and $H_1 = \max_{1 \le i \le m} \|a_i\|^2$. When $\mu > 0$, $f$ is also $\mu$-strongly convex and therefore satisfies both~\eqref{eq:quasar_convex_def} with $\gamma = 1$ and the $\mu$-PL condition~\eqref{eq:pl_def}.
\end{example}

Beyond logistic regression, Vaswani, Sun, and Babanezhad~\cite[Section~2.1]{vaswani:2026} observed that several other supervised learning, reinforcement learning, and neural network objectives satisfy $(H_0, H_1)$-smoothness: binary classification with the exponential loss, linear multi-class classification, the softmax policy gradient objective for multi-armed bandits (and, by extension, Markov decision processes), two-layer neural networks with smooth bounded-derivative activations (see also~\cite{alimisis:2025} for $\ell_2$-regularized two-layer networks and deep linear networks), and generalized linear models with the logistic link function.

Our convergence analysis builds on the local quadratic upper bound for $(H_0, H_1)$-smooth functions proved in~\cite[Lemma~7]{vaswani:2026}. Applying~\cite[Lemma~7]{vaswani:2026} in the Euclidean norm ($p = q = 2$) to the nonnegative shifted objective $f(x) - f^*$ (or $f(x) - f_{\inf}$ when $f$ is defined on $\mathbb{R}^n$, with $H_0$ absorbing $H_1(f^* - f_{\inf})$ as noted after Definition~\ref{def:H0H1_smoothness}) yields the following estimate without an exponential factor $e$ and without any sign restriction on $\langle \nabla f(x), y - x \rangle$.

\begin{lemma}[Quadratic upper bound~{\cite[Lemma~7]{vaswani:2026}}]\label{lem:descent_H0H1}
    Let $f$ be twice continuously differentiable and $(H_0, H_1)$-smooth with $H_0, H_1 \ge 0$. Then for all $x, y \in Q$ satisfying $H_1 \|y - x\|^2 \le 1$ (equivalently, $\|y - x\| \le 1/\sqrt{H_1}$ when $H_1 > 0$),
    \begin{equation}\label{eq:descent_H0H1_exact}
        f(y) \le f(x) + \langle \nabla f(x), y - x \rangle + \big(H_0 + H_1 (f(x) - f^*)\big) \|y - x\|^2.
    \end{equation}
\end{lemma}

\section{Step-Size Selection Without Knowing \texorpdfstring{$f^*$}{f*}}\label{sec:step_choice}

At iteration $k$ of the Frank--Wolfe method, given $x^k \in Q$, we call the linear minimization oracle (LMO)
\begin{equation}\label{eq:lmo_def}
    s^k \in \argmin_{s \in Q} \langle \nabla f(x^k), s \rangle, \qquad d^k := s^k - x^k, \qquad \|d^k\| \le D,
\end{equation}
and evaluate the Frank--Wolfe duality gap
\begin{equation}\label{eq:fw_gap_def}
    G_k := G(x^k) = \max_{s \in Q} \langle \nabla f(x^k), x^k - s \rangle = -\langle \nabla f(x^k), d^k \rangle = |\langle \nabla f(x^k), d^k \rangle| \ge 0,
\end{equation}
where the equality uses the optimality of $s^k$ in~\eqref{eq:lmo_def}. When $f$ is $\gamma$-quasar-convex on $Q$ with $\gamma \in (0, 1]$, Definition~\ref{def:quasar_convex} and~\eqref{eq:fw_gap_def} imply
\begin{equation}\label{eq:gap_bounds_residual}
    0 \le f(x^k) - f^* \le \frac{1}{\gamma} \langle \nabla f(x^k), x^k - x^* \rangle \le \frac{1}{\gamma} G_k.
\end{equation}

For $(L_0, L_1)$-smooth objectives, the Frank--Wolfe step size analyzed in~\cite{vyguzov:2026} is
\begin{equation}\label{eq:step_L0L1_ref}
    h_k = \min\left\{1, \frac{G_k}{e \big(L_0 + L_1 \|\nabla f(x^k)\|\big) \|d^k\|^2}\right\}.
\end{equation}
Under $(H_0, H_1)$-smoothness~\eqref{eq:H0H1_def}, the curvature bound involves the unknown residual $f(x^k) - f^*$. By~\eqref{eq:gap_bounds_residual}, however, this residual is upper bounded by $\gamma^{-1} G_k$:
\begin{equation}\label{eq:hessian_bound_by_gap}
    \|\nabla^2 f(x^k)\| \le H_0 + H_1 \big(f(x^k) - f^*\big) \le \widehat{H}_k := H_0 + \frac{H_1}{\gamma} G_k.
\end{equation}
Replacing $L_0 + L_1 \|\nabla f(x^k)\|$ in~\eqref{eq:step_L0L1_ref} by $\widehat{H}_k$ and minimizing the quadratic upper bound $f(x^k) - h_k G_k + \widehat{H}_k h_k^2 \|d^k\|^2$ from Lemma~\ref{lem:descent_H0H1} over $h_k \in [0, 1]$ yields the short step size
\begin{equation}\label{eq:step_size_gap_explicit}
    h_k = \min\left\{1, \frac{G_k}{2 \widehat{H}_k \|d^k\|^2}\right\}
    = \min\left\{1, \frac{|\langle \nabla f(x^k), d^k \rangle|}{2 \big(H_0 + H_1 \gamma^{-1} |\langle \nabla f(x^k), d^k \rangle|\big) \|d^k\|^2}\right\}
\end{equation}
for $G_k > 0$ and $\|d^k\| > 0$ (and $h_k = 0$ if $G_k = 0$ or $\|d^k\| = 0$). In the convex case ($\gamma = 1$), $\widehat{H}_k = H_0 + H_1 G_k$. Notice that~\eqref{eq:step_size_gap_explicit} requires no knowledge or estimate of $f^*$ and contains no factor $e$. Using this short step size rather than a predetermined open-loop schedule (such as $2 / (k + 2)$) is what produces a linear convergence regime for $\gamma$-quasar-convex functions regardless of whether $f$ is convex: the step adapts directly to $\widehat{H}_k$ and $\|d^k\|^2$ so that each fractional step extracts a constant fraction of the duality gap.

\begin{algorithm}[htbp]
    \caption{Frank--Wolfe Method for $(H_0, H_1)$-Smooth Problems}
    \label{alg:H0H1_FW}
    \begin{algorithmic}[1]
        \REQUIRE Parameters $H_0, H_1 \ge 0$ with $H_0 + H_1 > 0$, $\gamma \in (0, 1]$ ($\gamma = 1$ for convex $f$), initial point $x^0 \in Q$, iteration limit $N$, stopping tolerance $\Delta > 0$.
        \FOR{$k = 0, 1, \ldots, N - 1$}
        \STATE Compute $\nabla f(x^k)$, $s^k$ and $d^k$ via~\eqref{eq:lmo_def}, and $G_k$ via~\eqref{eq:fw_gap_def}.
        \IF{$G_k \le \Delta$}
        \RETURN $x^k$
        \ENDIF
        \STATE Compute $\widehat{H}_k$ via~\eqref{eq:hessian_bound_by_gap}, $h_k$ via~\eqref{eq:step_size_gap_explicit}, and set $x^{k+1} = x^k + h_k d^k$.
        \ENDFOR
        \RETURN $x^N$
    \end{algorithmic}
\end{algorithm}

\begin{proposition}[Accuracy at termination]\label{prop:stopping_quality}
    If $f$ is $\gamma$-quasar-convex on $Q$ and Algorithm~\ref{alg:H0H1_FW} terminates at iteration $k$ with $G_k \le \Delta$, then $f(x^k) - f^* \le \Delta / \gamma$ (in particular, $f(x^k) - f^* \le \Delta$ when $f$ is convex).
\end{proposition}
\begin{proof}
    The claim follows immediately from~\eqref{eq:gap_bounds_residual}.
\end{proof}

We next show that the step size~\eqref{eq:step_size_gap_explicit} enforces the displacement bound $H_1 \|x^{k+1} - x^k\|^2 \le 1$ of Lemma~\ref{lem:descent_H0H1} and guarantees a per-step objective decrease.

\begin{lemma}[Local smoothness condition and one-step descent]\label{lem:one_step_descent}
    Suppose $f$ is $(H_0, H_1)$-smooth on $Q$ with $H_0 + H_1 > 0$, $G_k > 0$, $f(x^k) - f^* \le \gamma^{-1} G_k$ holds at $x^k$ with $\gamma \in (0, 1]$, and $h_k$ is chosen by~\eqref{eq:step_size_gap_explicit}. Then $x^{k+1} = x^k + h_k d^k$ satisfies
    \begin{equation}\label{eq:local_radius_guarantee}
        H_1 \|x^{k+1} - x^k\|^2 = H_1 h_k^2 \|d^k\|^2 \le \frac{\gamma}{2} \le \frac{1}{2} < 1,
    \end{equation}
    and the one-step decrease in the objective satisfies
    \begin{equation}\label{eq:descent_per_step}
        f(x^k) - f(x^{k+1}) \ge
        \begin{cases}
            \dfrac{G_k^2}{4 \widehat{H}_k \|d^k\|^2}, & h_k < 1, \\[3mm]
            \dfrac{G_k}{2}, & h_k = 1.
        \end{cases}
    \end{equation}
\end{lemma}
\begin{proof}
    By~\eqref{eq:step_size_gap_explicit}, we have both $h_k \le 1$ and $h_k \|d^k\|^2 \le G_k / (2 \widehat{H}_k)$. Multiplying these two inequalities and using $(H_1 / \gamma) G_k \le \widehat{H}_k$ gives~\eqref{eq:local_radius_guarantee}. Since $H_1 \|x^{k+1} - x^k\|^2 < 1$ and $H_0 + H_1(f(x^k) - f^*) \le \widehat{H}_k$, Lemma~\ref{lem:descent_H0H1} applies with $x = x^k$ and $y = x^{k+1}$, yielding
    \[
        f(x^k) - f(x^{k+1}) \ge h_k G_k - \widehat{H}_k h_k^2 \|d^k\|^2.
    \]
    Substituting $h_k = G_k / (2 \widehat{H}_k \|d^k\|^2)$ when $h_k < 1$, and using $2 \widehat{H}_k \|d^k\|^2 \le G_k$ when $h_k = 1$, gives~\eqref{eq:descent_per_step}.
\end{proof}

\begin{remark}[Large-gap regime versus small-gap regime]\label{rem:regime1_nonconvex}
    On fractional steps ($h_k < 1$), the local curvature bound $\widehat{H}_k = H_0 + \frac{H_1}{\gamma} G_k$ splits iterations into two distinct regimes separated by the threshold $G_k = \gamma H_0 / H_1$:
    \begin{itemize}
        \item \emph{Large-gap regime} ($G_k \ge \gamma H_0 / H_1$, i.e., $\frac{H_1}{\gamma} G_k \ge H_0$): here $\widehat{H}_k \le \frac{2 H_1}{\gamma} G_k$. Applying only the diameter bound $\|d^k\| \le D$ in the first branch of~\eqref{eq:descent_per_step}, the gap $G_k$ cancels between numerator and denominator:
        \begin{equation}\label{eq:regime1_no_convexity_step}
            f(x^k) - f(x^{k+1}) \ge \frac{\gamma G_k}{8 H_1 D^2} > \frac{\gamma \Delta}{8 H_1 D^2}.
        \end{equation}
        Because $\gamma$-quasar-convexity~\eqref{eq:gap_bounds_residual} gives $G_k \ge \gamma(f(x^k) - f^*)$, inequality~\eqref{eq:regime1_no_convexity_step} directly yields linear contraction of the objective residual:
        \begin{equation}\label{eq:regime1_quasar_contraction}
            f(x^{k+1}) - f^* \le \left(1 - \frac{\gamma^2}{8 H_1 D^2}\right)\big(f(x^k) - f^*\big).
        \end{equation}
        Thus, $\gamma$-quasar-convexity alone gives linear convergence in the large-gap regime without convexity of $f$ or strong convexity of $Q$, and the contraction factor depends only on $\gamma$, $H_1$, and $D$.
        \item \emph{Small-gap regime} ($G_k < \gamma H_0 / H_1$, i.e., $H_0 > \frac{H_1}{\gamma} G_k$): once the duality gap drops below $\gamma H_0 / H_1$, the constant term dominates ($\widehat{H}_k < 2 H_0$) and $G_k$ no longer cancels in~\eqref{eq:descent_per_step}. Controlling this small-gap regime requires either strong convexity of $Q$ together with a positive gradient lower bound (Section~\ref{subsec:boundary_opt}) or an interior optimum under the Polyak--\L{}ojasiewicz condition (Section~\ref{subsec:interior_opt}).
    \end{itemize}
\end{remark}

\section{Iteration Complexity and Linear Convergence}\label{sec:complexity}

We focus on the linear-convergence regime because achieving a geometric rate for $\gamma$-quasar-convex objectives regardless of whether $f$ is convex is the main reason for using the short step size~\eqref{eq:step_size_gap_explicit}; by contrast, open-loop schedules such as $h_k = 2 / (k + 2)$ yield only sublinear convergence. As shown in Remark~\ref{rem:regime1_nonconvex}, fractional steps divide into two regimes: the \emph{large-gap regime} ($G_k \ge \gamma H_0 / H_1$), where $\gamma$-quasar-convexity alone already gives linear contraction~\eqref{eq:regime1_quasar_contraction}, and the \emph{small-gap regime} ($G_k < \gamma H_0 / H_1$), where $G_k$ is already small enough that $H_0$ dominates $\widehat{H}_k$. (Any full step $h_k = 1$ decreases the objective by at least $G_k / 2$.) We prove global linear convergence and iteration complexity bounds for Algorithm~\ref{alg:H0H1_FW} in two settings that control the small-gap regime:
\begin{enumerate}[label=(\roman*)]
    \item a boundary optimum on a $\lambda$-strongly convex set $Q$, where $\|\nabla f(x)\| \ge c > 0$ on $Q$; and
    \item an interior optimum on an arbitrary compact convex set $Q$, where $\nabla f(x^*) = 0$ and $f$ satisfies the $\mu$-Polyak--\L{}ojasiewicz condition (in particular, when $f$ is strongly quasar-convex~\cite{hermant:2024, ahookhosh:2026, khademi:2026}).
\end{enumerate}

\subsection{Boundary Optimum on Strongly Convex Sets}\label{subsec:boundary_opt}

On a $\lambda$-strongly convex set $Q$, the step direction norm $\|d^k\|^2$ is controlled by the Levitin--Polyak scaling inequality.

\begin{lemma}[Levitin--Polyak scaling~\cite{polyak_levitin:1966, garber_hazan:2015}]\label{lem:levitin_polyak_residual}
    Let $Q \subset \mathbb{R}^n$ be a $\lambda$-strongly convex compact set and suppose $\nabla f(x^k) \ne 0$. Then
    \begin{equation}\label{eq:levitin_polyak_classic}
        \|d^k\|^2 \le \frac{G_k}{2 \lambda \|\nabla f(x^k)\|}.
    \end{equation}
\end{lemma}
\begin{proof}
    By Definition~\ref{def:strongly_convex_set}, the point $z = \frac{x^k + s^k}{2} - \lambda \|d^k\|^2 \frac{\nabla f(x^k)}{\|\nabla f(x^k)\|}$ lies in $Q$. By the optimality of $s^k$ in~\eqref{eq:lmo_def},
    \[
        \langle \nabla f(x^k), s^k \rangle
        \le \langle \nabla f(x^k), z \rangle
        = \frac{1}{2}\langle \nabla f(x^k), x^k + s^k \rangle - \lambda \|\nabla f(x^k)\|\|d^k\|^2,
    \]
    which rearranges to~\eqref{eq:levitin_polyak_classic}.
\end{proof}

\begin{theorem}[Linear convergence on strongly convex sets]\label{teo:complexity_variant1}
    Let $f$ be $\gamma$-quasar-convex ($\gamma \in (0, 1]$) and $(H_0, H_1)$-smooth ($H_0, H_1 > 0$) on a $\lambda$-strongly convex compact set $Q \subset \mathbb{R}^n$ of diameter $D$, and suppose $\|\nabla f(x)\| \ge c > 0$ for all $x \in Q$. Assume that for some $N \ge 1$ the stopping rule of Algorithm~\ref{alg:H0H1_FW} has not triggered for $k = 0, \ldots, N - 1$, so $G_k > \Delta > 0$. Partition $\{0, \ldots, N - 1\}$ into:
    \begin{itemize}
        \item $T_1$ iterations in the \emph{large-gap regime}: fractional steps ($h_k < 1$) with $G_k \ge \gamma H_0 / H_1$ ($\frac{H_1}{\gamma} G_k \ge H_0$, where the gap dominates $\widehat{H}_k$),
        \item $T_2$ iterations in the \emph{small-gap regime}: fractional steps ($h_k < 1$) with $G_k < \gamma H_0 / H_1$ ($H_0 > \frac{H_1}{\gamma} G_k$, where $H_0$ dominates $\widehat{H}_k$),
        \item $T_3$ full-step iterations ($h_k = 1$).
    \end{itemize}
    Then $N = T_1 + T_2 + T_3$,
    \begin{equation}\label{eq:T1T2T3_bound_v1}
        \frac{\gamma \Delta}{8 H_1 D^2} T_1 + \frac{\lambda c \Delta}{4 H_0} T_2 + \frac{\Delta}{2} T_3 < f(x^0) - f^*,
    \end{equation}
    and with
    \begin{equation}\label{eq:q_def_v1}
        q_1 := \min\left\{\frac{\gamma}{2}, \frac{\gamma^2}{8 H_1 D^2}\right\}, \qquad
        q_2 := \min\left\{\frac{\gamma}{2}, \frac{\gamma \lambda c}{4 H_0}\right\}, \qquad
        q := \max\{q_1, q_2\},
    \end{equation}
    the objective residual contracts linearly:
    \begin{equation}\label{eq:linear_rate_v1}
        f(x^N) - f^*
        \le (1 - q_1)^{T_1} (1 - q_2)^{T_2} \left(1 - \frac{\gamma}{2}\right)^{T_3} \big(f(x^0) - f^*\big)
        \le (1 - q)^N \big(f(x^0) - f^*\big).
    \end{equation}
    Consequently, the number of iterations before $G_k \le \Delta$ triggers satisfies
    \begin{equation}\label{eq:iter_bound_v1}
        N \le \min\left\{\frac{\gamma \big(f(x^0) - f^*\big)}{q \Delta},\; 1 + \frac{1}{q} \ln \frac{\gamma \big(f(x^0) - f^*\big)}{q \Delta}\right\},
    \end{equation}
    at which point $f(x^k) - f^* \le \Delta / \gamma$.
\end{theorem}
\begin{proof}
    The three sets of iterations are mutually exclusive and exhaustive, so $N = T_1 + T_2 + T_3$.
    \begin{itemize}
        \item \emph{Large-gap regime} ($h_k < 1$, $G_k \ge \gamma H_0 / H_1$): Bound~\eqref{eq:regime1_no_convexity_step} yields $f(x^k) - f(x^{k+1}) \ge \frac{\gamma G_k}{8 H_1 D^2} > \frac{\gamma \Delta}{8 H_1 D^2}$ using only $\|d^k\| \le D$.
        \item \emph{Small-gap regime} ($h_k < 1$, $G_k < \gamma H_0 / H_1$): Here $\widehat{H}_k < 2 H_0$. Combining the first branch of~\eqref{eq:descent_per_step} with Lemma~\ref{lem:levitin_polyak_residual} and $\|\nabla f(x^k)\| \ge c$ gives
        \[
            f(x^k) - f(x^{k+1})
            \ge \frac{\lambda \|\nabla f(x^k)\|}{2 \widehat{H}_k} G_k
            > \frac{\lambda c}{4 H_0} G_k
            > \frac{\lambda c \Delta}{4 H_0}.
        \]
        \item \emph{Full step} ($h_k = 1$): The second branch of~\eqref{eq:descent_per_step} gives $f(x^k) - f(x^{k+1}) \ge \frac{1}{2} G_k > \frac{\Delta}{2}$.
    \end{itemize}
    Summing these bounds over $k = 0, \ldots, N - 1$ and using $f(x^N) \ge f^*$ gives~\eqref{eq:T1T2T3_bound_v1}.

    Next, set $q_3 := \gamma / 2$. Since $q_i \le \gamma / 2 < 1$ for $i \in \{1, 2, 3\}$ and $G_k \ge \gamma (f(x^k) - f^*)$ by~\eqref{eq:gap_bounds_residual}, every iteration $k$ in group~$i$ ($i=1$ large-gap, $i=2$ small-gap, $i=3$ full step) satisfies
    \begin{equation}\label{eq:one_step_contraction_general}
        f(x^k) - f(x^{k+1}) \ge \frac{q_i}{\gamma} G_k \ge q_i \big(f(x^k) - f^*\big),
    \end{equation}
    which rearranges to $f(x^{k+1}) - f^* \le (1 - q_i)(f(x^k) - f^*)$. Applying this recursively over $k = 0, \ldots, N - 1$ and noting that $q = \max\{q_1, q_2\} \le q_3$ yields~\eqref{eq:linear_rate_v1}.

    To obtain~\eqref{eq:iter_bound_v1}, note first that by~\eqref{eq:one_step_contraction_general} and $G_k > \Delta$, each iteration $k \le N - 1$ satisfies $f(x^k) - f(x^{k+1}) > (q / \gamma)\Delta$, so telescoping gives $N < \frac{\gamma (f(x^0) - f^*)}{q \Delta}$. For the logarithmic bound, at iteration $N - 1$ we have
    \[
        \frac{q \Delta}{\gamma} < f(x^{N-1}) - f(x^N) \le f(x^{N-1}) - f^* \le (1 - q)^{N-1} \big(f(x^0) - f^*\big) \le \exp\!\big(-q(N-1)\big) \big(f(x^0) - f^*\big),
    \]
    which solves to $N \le 1 + \frac{1}{q} \ln \frac{\gamma (f(x^0) - f^*)}{q \Delta}$.
\end{proof}

\begin{remark}[Convex case and comparison with $(L_0, L_1)$-smoothness]\label{rem:boundary_L0L1_comparison}
    When $f$ is convex ($\gamma = 1$), the contraction rates in~\eqref{eq:q_def_v1} simplify to $q_1 = \min\big\{\frac{1}{2}, \frac{1}{8 H_1 D^2}\big\}$ and $q_2 = \min\big\{\frac{1}{2}, \frac{\lambda c}{4 H_0}\big\}$. Unlike the $(L_0, L_1)$-smooth Frank--Wolfe analysis on strongly convex sets~\cite{vyguzov:2026}, where the step~\eqref{eq:step_L0L1_ref} carries the exponential factor $e$ and where linear contraction in the gradient-dominated regime $L_1 \|\nabla f(x^k)\| \ge L_0$ relies on the strong convexity parameter $\lambda$ through the Levitin--Polyak bound~\eqref{eq:levitin_polyak_classic} to cancel $\|\nabla f(x^k)\|$ (yielding $q_1^{(L_0, L_1)} \propto \lambda / (e L_1)$ and $q_2^{(L_0, L_1)} \propto \lambda c / (e L_0)$), here $q_1$ does not depend on $\lambda$ or $c$ and neither rate contains the factor $e$. Under $(H_0, H_1)$-smoothness, the local curvature bound $\widehat{H}_k = H_0 + \gamma^{-1} H_1 G_k$ also decays to $H_0$ as $G_k \to 0$, whereas under $(L_0, L_1)$-smoothness the estimate $L_0 + L_1 \|\nabla f(x^k)\|$ stays bounded below by $L_0 + L_1 c$ at a boundary optimum where $\|\nabla f(x^*)\| \ge c > 0$. Even when $c = 0$, the Cauchy--Schwarz bound $\|\nabla f(x^k)\| \ge G_k / D > \Delta / D$ in the small-gap regime still yields a finite iteration bound with $c$ replaced by $\Delta / D$.
\end{remark}

\subsection{Interior Optimum Under the Polyak--\L{}ojasiewicz Condition}\label{subsec:interior_opt}

When a minimizer $x^*$ lies in the interior of $Q$, we have $\nabla f(x^*) = 0$, so the uniform gradient lower bound $\|\nabla f(x)\| \ge c > 0$ of Theorem~\ref{teo:complexity_variant1} no longer holds. In this setting, linear convergence still follows under the $\mu$-Polyak--\L{}ojasiewicz condition~\eqref{eq:pl_def}, without requiring strong convexity of $Q$.

A nonconvex subclass that satisfies both $\gamma$-quasar-convexity~\eqref{eq:quasar_convex_def} and the Polyak--\L{}ojasiewicz condition~\eqref{eq:pl_def} is the class of $(\gamma, \mu_q)$-strongly quasar-convex functions ($\gamma \in (0, 1]$, $\mu_q > 0$)~\cite{hermant:2024, ahookhosh:2026, khademi:2026}, defined by
\begin{equation}\label{eq:strong_quasar_def}
    f^* \ge f(x) + \frac{1}{\gamma}\langle \nabla f(x), x^* - x \rangle + \frac{\mu_q}{2}\|x^* - x\|^2 \qquad \forall x \in Q.
\end{equation}
As proved in~\cite[Proposition~1, p.~5]{hermant:2024}, every differentiable $(\gamma, \mu_q)$-strongly quasar-convex function satisfies the $\mu$-PL inequality~\eqref{eq:pl_def} with $\mu = \gamma^2 \mu_q$ (as well as $\frac{\gamma \mu_q}{2 - \gamma}$-quadratic growth), so Theorem~\ref{teo:interior_pl} below applies directly with $\mu = \gamma^2 \mu_q$. Strong quasar-convexity strictly extends strong convexity and strong star-convexity~\cite{ahookhosh:2026, khademi:2026}. Concrete nonconvex examples studied in~\cite{ahookhosh:2026} include polar-modulated radial objectives $h(x) = \psi(\|x\|)\,g(x / \|x\|)$ with a strongly quasar-convex radial profile $\psi$ and $g \ge 1$ on the unit sphere~\cite[Fact~8]{ahookhosh:2026} (see also~\cite{hermant:2024}), the population squared-risk objective for a generalized linear model with ReLU activation over a bounded region around the ground-truth vector~\cite[Section~5.1, Proposition~56]{ahookhosh:2026}, and nonsmooth robust multi-task regression objectives~\cite[Section~5.2, Proposition~57]{ahookhosh:2026}.

Suppose there exists $r > 0$ such that the closed Euclidean ball of radius $r$ around $x^*$ is contained in $Q$:
\begin{equation}\label{eq:interior_ball}
    B(x^*, r) := \{x \in \mathbb{R}^n : \|x - x^*\| \le r\} \subset Q,
\end{equation}
that is, $\dist(x^*, \partial Q) \ge r > 0$. This yields a lower bound on the Frank--Wolfe duality gap in terms of the gradient norm (see, e.g.,~\cite{guelat_marcotte:1986, lacoste_jaggi:2015}).

\begin{lemma}[Duality gap lower bound for an interior optimum]\label{lem:interior_gap_bound}
    Let $Q \subset \mathbb{R}^n$ be a compact convex set and suppose $f$ is $\gamma$-quasar-convex on $Q$ with respect to an interior minimizer $x^*$ satisfying~\eqref{eq:interior_ball}. Then for every $x^k \in Q$,
    \begin{equation}\label{eq:interior_gap_ineq}
        G_k \ge \gamma\big(f(x^k) - f^*\big) + r \|\nabla f(x^k)\| \ge r \|\nabla f(x^k)\|.
    \end{equation}
\end{lemma}
\begin{proof}
    If $\nabla f(x^k) = 0$, then $G_k = 0$ and~\eqref{eq:quasar_convex_def} gives $f(x^k) - f^* \le 0$, so~\eqref{eq:interior_gap_ineq} holds trivially. Otherwise, set
    \[
        s := x^* - r \frac{\nabla f(x^k)}{\|\nabla f(x^k)\|}.
    \]
    Since $\|s - x^*\| = r$, condition~\eqref{eq:interior_ball} ensures $s \in Q$. Using~\eqref{eq:fw_gap_def} and~\eqref{eq:quasar_convex_def},
    \[
        G_k \ge \langle \nabla f(x^k), x^k - s \rangle
        = \langle \nabla f(x^k), x^k - x^* \rangle + r \|\nabla f(x^k)\|
        \ge \gamma\big(f(x^k) - f^*\big) + r \|\nabla f(x^k)\|,
    \]
    which establishes~\eqref{eq:interior_gap_ineq}.
\end{proof}

Combining Lemma~\ref{lem:interior_gap_bound} with the $\mu$-PL inequality~\eqref{eq:pl_def} gives linear contraction in the small-gap regime on any compact convex set $Q$.

\begin{theorem}[Linear convergence for an interior optimum under the PL condition]\label{teo:interior_pl}
    Let $Q \subset \mathbb{R}^n$ be a compact convex set of diameter $D$. Suppose $f\colon Q \to \mathbb{R}$ is $(H_0, H_1)$-smooth ($H_0, H_1 > 0$), $\gamma$-quasar-convex ($\gamma \in (0, 1]$) with respect to an interior minimizer $x^*$ satisfying $B(x^*, r) \subset Q$ ($r > 0$), and satisfies the $\mu$-Polyak--\L{}ojasiewicz condition~\eqref{eq:pl_def} on $Q$. Assume that for some $N \ge 1$ the stopping rule of Algorithm~\ref{alg:H0H1_FW} has not triggered for $k = 0, \ldots, N - 1$ ($G_k > \Delta > 0$), and let $T_1, T_2, T_3$ denote the iteration counts in the large-gap regime, the small-gap regime, and full-step iterations as in Theorem~\ref{teo:complexity_variant1}. Then $N = T_1 + T_2 + T_3$,
    \begin{equation}\label{eq:T1T2T3_bound_pl}
        \frac{\gamma \Delta}{8 H_1 D^2} T_1 + \frac{\Delta^2}{8 H_0 D^2} T_2 + \frac{\Delta}{2} T_3 < f(x^0) - f^*,
    \end{equation}
    and with
    \begin{equation}\label{eq:q_def_pl}
        q_1 := \min\left\{\frac{\gamma}{2}, \frac{\gamma^2}{8 H_1 D^2}\right\}, \qquad
        q_2^{\mathrm{PL}} := \min\left\{\frac{\gamma}{2}, \frac{\mu r^2}{4 H_0 D^2}\right\}, \qquad
        q_{\mathrm{PL}} := \max\{q_1, q_2^{\mathrm{PL}}\},
    \end{equation}
    the objective residual contracts linearly:
    \begin{equation}\label{eq:linear_rate_pl}
        f(x^N) - f^*
        \le (1 - q_1)^{T_1} \big(1 - q_2^{\mathrm{PL}}\big)^{T_2} \left(1 - \frac{\gamma}{2}\right)^{T_3} \big(f(x^0) - f^*\big)
        \le (1 - q_{\mathrm{PL}})^N \big(f(x^0) - f^*\big).
    \end{equation}
    Moreover, with $\eta_{\Delta} := \min\!\left\{\frac{\gamma \Delta}{8 H_1 D^2},\, \frac{\Delta^2}{8 H_0 D^2},\, \frac{\Delta}{2}\right\}$, the number of iterations before $G_k \le \Delta$ triggers satisfies
    \begin{equation}\label{eq:iter_bound_pl}
        N \le \min\left\{\frac{f(x^0) - f^*}{\eta_{\Delta}},\; 1 + \frac{1}{q_{\mathrm{PL}}} \ln \frac{f(x^0) - f^*}{\eta_{\Delta}}\right\},
    \end{equation}
    at which point $f(x^k) - f^* \le \Delta / \gamma$.
\end{theorem}
\begin{proof}
    The large-gap regime and full steps do not depend on the location of $x^*$ or on $\|\nabla f(x^k)\|$: as in Theorem~\ref{teo:complexity_variant1}, every large-gap iteration ($h_k < 1$, $G_k \ge \gamma H_0 / H_1$) satisfies
    \[
        f(x^k) - f(x^{k+1}) \ge \frac{\gamma G_k}{8 H_1 D^2} > \frac{\gamma \Delta}{8 H_1 D^2}
        \qquad\text{and}\qquad
        f(x^k) - f(x^{k+1}) \ge q_1 \big(f(x^k) - f^*\big),
    \]
    and every full-step iteration ($h_k = 1$) satisfies $f(x^k) - f(x^{k+1}) \ge \frac{1}{2} G_k > \frac{\Delta}{2}$ as well as $f(x^k) - f(x^{k+1}) \ge \frac{\gamma}{2}(f(x^k) - f^*)$.

    In the small-gap regime ($h_k < 1$ and $G_k < \gamma H_0 / H_1$), we have $\widehat{H}_k < 2 H_0$. Using the first branch of~\eqref{eq:descent_per_step} and $\|d^k\| \le D$ gives
    \[
        f(x^k) - f(x^{k+1}) \ge \frac{G_k^2}{4 \widehat{H}_k \|d^k\|^2} > \frac{G_k^2}{8 H_0 D^2} > \frac{\Delta^2}{8 H_0 D^2}.
    \]
    Summing these per-step bounds over the large-gap, small-gap, and full-step iterations yields~\eqref{eq:T1T2T3_bound_pl}. Applying Lemma~\ref{lem:interior_gap_bound} and the $\mu$-PL inequality~\eqref{eq:pl_def} to the small-gap bound gives
    \begin{equation}\label{eq:regime2_pl_descent}
        f(x^k) - f(x^{k+1})
        > \frac{G_k^2}{8 H_0 D^2}
        \ge \frac{r^2 \|\nabla f(x^k)\|^2}{8 H_0 D^2}
        \ge \frac{\mu r^2}{4 H_0 D^2} \big(f(x^k) - f^*\big)
        \ge q_2^{\mathrm{PL}} \big(f(x^k) - f^*\big).
    \end{equation}
    Thus $f(x^{k+1}) - f^* \le (1 - q_2^{\mathrm{PL}})(f(x^k) - f^*)$ on every small-gap iteration. Combining all iterations over $k = 0, \ldots, N - 1$ gives~\eqref{eq:linear_rate_pl}.

    Finally, every iteration $k \le N - 1$ decreases the objective by strictly more than $\eta_{\Delta}$, so telescoping gives $N < (f(x^0) - f^*) / \eta_{\Delta}$, and at $k = N - 1$ we have
    \[
        \eta_{\Delta} < f(x^{N-1}) - f(x^N) \le f(x^{N-1}) - f^* \le (1 - q_{\mathrm{PL}})^{N-1}\big(f(x^0) - f^*\big) \le \exp\!\big(-q_{\mathrm{PL}}(N-1)\big)\big(f(x^0) - f^*\big),
    \]
    which rearranges to~\eqref{eq:iter_bound_pl}.
\end{proof}

\begin{remark}[Stronger small-gap rate when $Q$ is also $\lambda$-strongly convex]\label{rem:interior_strong_convex_set}
    Theorem~\ref{teo:interior_pl} holds on any compact convex set $Q$, including polytopes. If $Q$ is additionally $\lambda$-strongly convex, combining Lemma~\ref{lem:levitin_polyak_residual} with Lemma~\ref{lem:interior_gap_bound} in the small-gap regime gives
    \[
        f(x^k) - f(x^{k+1})
        \ge \frac{\lambda \|\nabla f(x^k)\|}{2 \widehat{H}_k} G_k
        > \frac{\lambda r \|\nabla f(x^k)\|^2}{4 H_0}
        \ge \frac{\lambda \mu r}{2 H_0} \big(f(x^k) - f^*\big).
    \]
    Hence, on a $\lambda$-strongly convex set with an interior optimum, the small-gap contraction factor improves to
    \[
        q_2^{\mathrm{PL},\lambda} := \min\left\{\frac{\gamma}{2},\; \frac{\mu}{2 H_0} \max\!\left\{\frac{r^2}{2 D^2},\; \lambda r\right\}\right\}.
    \]
    The Levitin--Polyak term $\lambda r$ dominates $\frac{r^2}{2 D^2}$ whenever $r < 2 \lambda D^2$; in particular, when $x^*$ lies close to the boundary of $Q$ (small $r$), strong convexity of $Q$ improves the dependence on the interior margin from $O(r^2)$ to $O(r)$.
\end{remark}

\begin{remark}[Role of quasar-convexity and comparison with $(L_0, L_1)$-smoothness]\label{rem:nonquasar_pl}
    The small-gap contraction~\eqref{eq:regime2_pl_descent} uses only Lemma~\ref{lem:one_step_descent}, the bound $G_k \ge r \|\nabla f(x^k)\|$ (which holds for any differentiable function whenever $B(x^*, r) \subset Q$ and $\langle \nabla f(x^k), x^k - x^* \rangle \ge 0$), and the $\mu$-PL inequality~\eqref{eq:pl_def}. Quasar-convexity~\eqref{eq:quasar_convex_def} certifies the upper bound $f(x^k) - f^* \le \gamma^{-1} G_k$ in~\eqref{eq:hessian_bound_by_gap}, ensures linear convergence in the large-gap regime (Remark~\ref{rem:regime1_nonconvex}), and provides the stopping accuracy in Proposition~\ref{prop:stopping_quality}.

    Compared with $(L_0, L_1)$-smoothness at an interior optimum under the $\mu$-PL condition, the gap-based short step~\eqref{eq:step_size_gap_explicit} differs in both regimes. When $\|\nabla f(x^k)\|$ is large ($L_1 \|\nabla f(x^k)\| \ge L_0$), substituting the $(L_0, L_1)$-smooth step~\eqref{eq:step_L0L1_ref} and $G_k \ge r \|\nabla f(x^k)\|$ into the one-step descent bound cancels only one power of $\|\nabla f(x^k)\|$. On a general compact convex set $Q$, this yields $f(x^k) - f(x^{k+1}) \ge \frac{r^2 \|\nabla f(x^k)\|}{4 e L_1 D^2} \ge \frac{r^2 \sqrt{2\mu}}{4 e L_1 D^2}\sqrt{f(x^k) - f^*}$, which contracts $\sqrt{f(x^k) - f^*}$ by a constant additive amount per step instead of contracting $f(x^k) - f^*$ linearly (unless $Q$ is strongly convex). Under $(H_0, H_1)$-smoothness, $G_k$ cancels directly in the large-gap regime and gives the linear contraction~\eqref{eq:regime1_quasar_contraction} on any compact convex set $Q$. Once the iterate enters the small-gap (respectively small-gradient) regime, both analyses give a small-gap rate proportional to $\mu r^2 / (H_0 D^2)$ (respectively $\mu r^2 / (e L_0 D^2)$), while Theorem~\ref{teo:interior_pl} avoids the factor $e$ and applies to $\gamma$-quasar-convex objectives.
\end{remark}

\section{Nonconvex Case Under Gap-Dependent Smoothness}\label{sec:nonconvex}

When $f$ is nonconvex and does not satisfy the quasar-convexity inequality~\eqref{eq:quasar_convex_def}, the objective residual $f(x) - f^*$ is neither bounded by the duality gap nor indicative of first-order stationarity: finding a global minimum of a general nonconvex function over a compact set is computationally intractable, and points with a small residual may lie away from stationary points. As in~\cite{lacoste:2016}, the standard stationarity measure for the constrained problem~\eqref{eq:prob_def} is the Frank--Wolfe duality gap $G(x) = \max_{s \in Q} \langle \nabla f(x), x - s \rangle$, which is nonnegative and computable via a single call to the LMO~\eqref{eq:lmo_def}. Its stationarity properties are collected below.

\begin{proposition}[Stationarity measure]\label{prop:stationarity}
    Let $Q \subset \mathbb{R}^n$ be a compact convex set, $f\colon Q \to \mathbb{R}$ be differentiable, and $x \in Q$. Then:
    \begin{enumerate}[label=\arabic*),leftmargin=2.5em,itemsep=1pt]
        \item $G(x) \ge 0$, and $G(x) = 0$ if and only if $\langle \nabla f(x), s - x \rangle \ge 0$ for all $s \in Q$, i.e., $x$ is a first-order stationary point of~\eqref{eq:prob_def};
        \item $G(x) \le \eta$ if and only if $\langle \nabla f(x), s - x \rangle \ge -\eta$ for all $s \in Q$, i.e., $x$ is $\eta$-approximately stationary in the variational-inequality sense;
        \item if $B(x, \rho) \subset Q$ for some $\rho > 0$, then $G(x) \ge \rho \|\nabla f(x)\|$;
        \item if $f$ is $\gamma$-quasar-convex on $Q$ ($\gamma \in (0, 1]$), then $G(x) \ge \gamma(f(x) - f^*)$.
    \end{enumerate}
\end{proposition}
\begin{proof}
    Items~1 and~2 follow directly from the definition $G(x) = \max_{s \in Q} \langle \nabla f(x), x - s \rangle$ (taking $s = x$ gives $G(x) \ge 0$). For Item~3, the claim is trivial when $\nabla f(x) = 0$; otherwise $s := x - \rho \nabla f(x) / \|\nabla f(x)\| \in B(x, \rho) \subset Q$, so $G(x) \ge \langle \nabla f(x), x - s \rangle = \rho \|\nabla f(x)\|$. Item~4 is~\eqref{eq:gap_bounds_residual}.
\end{proof}

The interior-ball condition in Item~3 is necessary: at a boundary point of $Q$, a vanishing duality gap does not imply a small gradient norm.

\begin{example}[Boundary stationarity with nonzero gradient]\label{ex:boundary_stationarity}
    Let $Q = [0, 1]$ and $f(x) = c x$ with $c > 0$. At the minimizer $x = 0$, we have $G(0) = \max_{s \in [0, 1]} c(0 - s) = 0$, whereas $\|\nabla f(0)\| = c$ can be arbitrarily large.
\end{example}

Without quasar-convexity, $(H_0, H_1)$-smoothness~\eqref{eq:H0H1_def} does not provide an observable upper bound on $\|\nabla^2 f(x^k)\|$ in terms of $G(x^k)$. To analyze general nonconvex constrained problems while keeping the curvature bound computable from the LMO, we replace the objective residual in Definition~\ref{def:H0H1_smoothness} by the duality gap $G(x)$.

\begin{definition}[Gap-dependent $(H_0, H_1)$-smoothness]\label{def:gap_smoothness}
    A twice continuously differentiable function $f\colon Q \to \mathbb{R}$ is \emph{gap-dependent $(H_0, H_1)$-smooth} on $Q$ ($H_0, H_1 \ge 0$) if for all $x \in Q$,
    \begin{equation}\label{eq:gap_H0H1_def}
        \|\nabla^2 f(x)\| \le H_0 + H_1 G(x),
    \end{equation}
    where $G(x) = \max_{s \in Q} \langle \nabla f(x), x - s \rangle$.
\end{definition}

By~\eqref{eq:gap_bounds_residual}, every $\gamma$-quasar-convex (in particular, every convex) $(H_0, H_1)$-smooth function satisfies~\eqref{eq:gap_H0H1_def} with parameters $(H_0, H_1 / \gamma)$. Moreover, every $L$-smooth nonconvex function satisfies~\eqref{eq:gap_H0H1_def} with $(L, 0)$. The class also includes nonconvex objectives that are neither quasar-convex nor Polyak--\L{}ojasiewicz and whose global Lipschitz constant grows with the domain size while $(H_0, H_1)$ remain fixed.

\begin{example}[Nonconvex quartic objective on a Euclidean ball]\label{ex:nonconvex_quartic}
    Consider the double-well quartic objective $f(x) = \frac{1}{4}\|x\|^4 - \frac{1}{2}\|x\|^2$ on the Euclidean ball $Q = \{x \in \mathbb{R}^n : \|x\| \le R\}$ with radius $R > 1$. Here $\nabla f(x) = (\|x\|^2 - 1) x$ and $\nabla^2 f(x) = (\|x\|^2 - 1) I + 2 x x^\top$, so $\|\nabla^2 f(x)\| = \max\{|3\|x\|^2 - 1|,\, |\|x\|^2 - 1|\}$. The minimum $f^* = -1/4$ is attained on the unit sphere $\|x^*\| = 1$. Since $\nabla^2 f(0) = -I \prec 0$ and $\nabla f(0) = 0$ while $f(0) - f^* = 1/4 > 0$, $f$ is nonconvex, fails $\gamma$-quasar-convexity~\eqref{eq:quasar_convex_def} for every $\gamma > 0$, and fails the PL condition~\eqref{eq:pl_def} on $Q$. On $Q$, the duality gap is
    \[
        G(x) = \langle \nabla f(x), x \rangle + R \|\nabla f(x)\| = (\|x\|^2 - 1)\|x\|^2 + R |\|x\|^2 - 1| \|x\|.
    \]
    For $\|x\| \le 1$, we have $\|\nabla^2 f(x)\| \le 2 \le 3 + G(x)$. For $\|x\| > 1$, letting $t := \|x\|^2 > 1$, we have $G(x) > (t - 1)t$ and
    \[
        \|\nabla^2 f(x)\| = 3t - 1 = (t - 1)t + 3 - (t - 2)^2 \le 3 + (t - 1)t < 3 + G(x).
    \]
    Hence $f$ satisfies~\eqref{eq:gap_H0H1_def} on $Q$ with $H_0 = 3$ and $H_1 = 1$ independent of $R$ and $n$, whereas the global gradient Lipschitz constant on $Q$ is $L = 3 R^2 - 1$.
\end{example}

In the convex and $\gamma$-quasar-convex settings of Sections~\ref{sec:step_choice}--\ref{sec:complexity}, the inequality $f(x) - f^* \le \gamma^{-1} G(x)$ links the objective residual to the duality gap, allowing direct application of Lemma~\ref{lem:descent_H0H1}. In the general nonconvex setting, however, the duality gap $G(x)$ is not related to the objective residual $f(x) - f^*$ (a non-global stationary point can have $G(x) = 0$ with $f(x) > f^*$, and a point near $f^*$ need not control $G$ along a segment), so Lemma~\ref{lem:descent_H0H1} can no longer be applied directly. We therefore need a separate local quadratic upper bound derived directly from the gap-dependent condition~\eqref{eq:gap_H0H1_def}. Because $G(x)$ is defined through maximization over $Q$, moving from $x$ to $y \in Q$ changes $G$ proportionally to the set diameter $D$; along any descent direction ($\langle \nabla f(x), y - x \rangle \le 0$), a Gr\"onwall argument yields such a bound without an exponential factor $e$.

\begin{lemma}[Local quadratic upper bound under gap-dependent smoothness]\label{lem:gap_quadratic_bound}
    Let $Q \subset \mathbb{R}^n$ be a compact convex set of diameter $D$, and suppose $f \in C^2(Q)$ satisfies~\eqref{eq:gap_H0H1_def} with $H_0, H_1 \ge 0$. Then for all $x, y \in Q$ satisfying $\langle \nabla f(x), y - x \rangle \le 0$ and $H_1 D \|y - x\| \le 1$,
    \begin{equation}\label{eq:gap_descent_exact}
        \begin{aligned}
            f(y) &\le f(x) + \langle \nabla f(x), y - x \rangle + (e - 2)\big(H_0 + H_1 G(x)\big)\|y - x\|^2 \\
                 &\le f(x) + \langle \nabla f(x), y - x \rangle + \big(H_0 + H_1 G(x)\big)\|y - x\|^2.
        \end{aligned}
    \end{equation}
    When $H_1 = 0$, the coefficient $(e - 2)$ in~\eqref{eq:gap_descent_exact} improves to $1/2$.
\end{lemma}
\begin{proof}
    Set $x(t) := x + t(y - x) \in Q$ for $t \in [0, 1]$ and $\psi(t) := \|\nabla f(x(t)) - \nabla f(x)\|$. For any $s \in Q$ and $t \in [0, 1]$, using $\langle \nabla f(x), y - x \rangle \le 0$ and $\|x(t) - s\| \le D$, we obtain
    \[
        \langle \nabla f(x(t)), x(t) - s \rangle
        = \langle \nabla f(x), x - s \rangle + t \langle \nabla f(x), y - x \rangle + \langle \nabla f(x(t)) - \nabla f(x), x(t) - s \rangle
        \le G(x) + D \psi(t).
    \]
    Maximizing over $s \in Q$ yields $G(x(t)) \le G(x) + D \psi(t)$. By the fundamental theorem of calculus and~\eqref{eq:gap_H0H1_def},
    \[
        \psi(t)
        = \left\|\int_0^t \nabla^2 f(x(\tau))(y - x)\, d\tau\right\|
        \le \|y - x\| \int_0^t \big(H_0 + H_1 G(x(\tau))\big)\, d\tau
        \le A t + B \int_0^t \psi(\tau)\, d\tau,
    \]
    where $A := (H_0 + H_1 G(x))\|y - x\|$ and $B := H_1 D \|y - x\| \in [0, 1]$. Define $w(t) := \int_0^t \psi(\tau)\, d\tau$. If $B = 0$ (which covers $H_1 = 0$ and $y = x$), then $\psi(t) \le A t$, so $w(1) \le A / 2$. If $B > 0$, then $w'(t) - B w(t) \le A t$ with $w(0) = 0$; multiplying by $e^{-B t}$ and integrating from $0$ to $1$ gives
    \[
        e^{-B} w(1) \le A \int_0^1 \tau e^{-B \tau}\, d\tau = A\,\frac{1 - (1 + B)e^{-B}}{B^2},
        \qquad\text{so}\qquad
        w(1) \le A\,\frac{e^B - 1 - B}{B^2}.
    \]
    Because $\frac{e^B - 1 - B}{B^2} = \sum_{m=0}^\infty \frac{B^m}{(m+2)!}$ increases on $(0, 1]$, we have $w(1) \le (e - 2) A < A$ for all $B \in (0, 1]$ (and $w(1) \le \frac{1}{2} A < (e - 2) A$ when $B = 0$). Finally,
    \[
        f(y) - f(x) - \langle \nabla f(x), y - x \rangle
        = \int_0^1 \langle \nabla f(x(t)) - \nabla f(x), y - x \rangle\, dt
        \le \|y - x\| w(1),
    \]
    which gives~\eqref{eq:gap_descent_exact}.
\end{proof}

For the convergence analysis, we must ensure at every iteration that $x^{k+1} = x^k + h_k d^k$ satisfies the local displacement condition $H_1 D \|x^{k+1} - x^k\| \le 1$ of Lemma~\ref{lem:gap_quadratic_bound}. Setting $\widehat{H}_k := H_0 + H_1 G_k$, notice that simply applying the uncapped short step~\eqref{eq:step_size_gap_explicit} at $\gamma = 1$,
\[
    h_k^{\mathrm{uncap}} = \min\left\{1,\; \frac{G_k}{2 \widehat{H}_k \|d^k\|^2}\right\},
\]
does not guarantee this requirement: when $h_k^{\mathrm{uncap}} < 1$, we have
\[
    H_1 D \|x^{k+1} - x^k\|
    = H_1 D h_k^{\mathrm{uncap}} \|d^k\|
    = \frac{H_1 G_k}{H_0 + H_1 G_k}\,\frac{D}{2 \|d^k\|},
\]
which exceeds $1$ whenever $\|d^k\| < \frac{D}{2}\,\frac{H_1 G_k}{H_0 + H_1 G_k}$ (and similarly $H_1 D \|d^k\|$ can exceed $1$ on a full step $h_k^{\mathrm{uncap}} = 1$). We therefore include the explicit cap $1 / (H_1 D \|d^k\|)$ in the step size:
\begin{equation}\label{eq:step_size_nonconvex}
    h_k = \min\left\{1,\; \frac{G_k}{2 \widehat{H}_k \|d^k\|^2},\; \frac{1}{H_1 D \|d^k\|}\right\}
\end{equation}
for $G_k > 0$ (and $h_k = 0$ if $G_k = 0$), where a fraction with zero denominator is interpreted as $+\infty$ (so the third branch drops out when $H_1 D = 0$, and the second when $\widehat{H}_k = 0$). Whenever $\|d^k\| \ge D / 2$ (and $h_k < 1$), the second branch is already bounded by $\frac{1}{2 H_1 \|d^k\|^2} \le \frac{1}{H_1 D \|d^k\|}$, so~\eqref{eq:step_size_nonconvex} coincides with~\eqref{eq:step_size_gap_explicit} at $\gamma = 1$; the third branch becomes active only when $\|d^k\| < D / 2$ and $H_1 G_k$ is large enough relative to $H_0$ (or on a full step with $H_1 D \|d^k\| > 1$). The resulting procedure is stated in Algorithm~\ref{alg:nonconvex_gap_FW}.

\begin{algorithm}[htbp]
    \caption{Frank--Wolfe Method for Nonconvex Gap-Dependent $(H_0, H_1)$-Smooth Problems}
    \label{alg:nonconvex_gap_FW}
    \begin{algorithmic}[1]
        \REQUIRE Parameters $H_0, H_1 \ge 0$, set diameter $D$, initial point $x^0 \in Q$, iteration limit $N \ge 1$, stopping tolerance $\Delta \ge 0$.
        \FOR{$k = 0, 1, \ldots, N - 1$}
        \STATE Compute $\nabla f(x^k)$, $s^k$ and $d^k$ via~\eqref{eq:lmo_def}, and $G_k$ via~\eqref{eq:fw_gap_def}.
        \IF{$G_k \le \Delta$}
        \RETURN $x^k$
        \ENDIF
        \STATE Set $\widehat{H}_k = H_0 + H_1 G_k$, compute $h_k$ via~\eqref{eq:step_size_nonconvex}, and set $x^{k+1} = x^k + h_k d^k$.
        \ENDFOR
        \RETURN $x^{k^*}$ with $k^* \in \argmin_{0 \le k < N} G_k$
    \end{algorithmic}
\end{algorithm}

\begin{lemma}[Monotonicity and one-step descent in the nonconvex case]\label{lem:nonconvex_descent}
    Suppose $f \in C^2(Q)$ satisfies~\eqref{eq:gap_H0H1_def} with $H_0, H_1 \ge 0$, and $x^{k+1} = x^k + h_k d^k$ with $h_k$ chosen by~\eqref{eq:step_size_nonconvex}. Then $f(x^{k+1}) \le f(x^k)$. Moreover, if $G_k > 0$, then
    \begin{equation}\label{eq:nc_descent_exact}
        f(x^k) - f(x^{k+1})
        \ge \min\left\{\frac{G_k^2}{4 \widehat{H}_k \|d^k\|^2},\; \frac{G_k}{2 H_1 D \|d^k\|},\; \frac{G_k}{2}\right\}
        \ge \min\left\{\frac{G_k^2}{4 (H_0 + H_1 G_k) D^2},\; \frac{G_k}{2}\right\},
    \end{equation}
    where fractions with zero denominator are interpreted as $+\infty$.
\end{lemma}
\begin{proof}
    If $G_k = 0$, then $h_k = 0$ and $f(x^{k+1}) = f(x^k)$. Suppose $G_k > 0$, which implies $\|d^k\| > 0$ and $D > 0$. By~\eqref{eq:step_size_nonconvex}, we have $h_k \in (0, 1]$, $\langle \nabla f(x^k), x^{k+1} - x^k \rangle = -h_k G_k < 0$, and $H_1 D \|x^{k+1} - x^k\| = H_1 D h_k \|d^k\| \le 1$. Lemma~\ref{lem:gap_quadratic_bound} therefore applies with $x = x^k$ and $y = x^{k+1}$:
    \[
        f(x^k) - f(x^{k+1}) \ge h_k G_k - \widehat{H}_k \|d^k\|^2 h_k^2 = h_k \big(G_k - \widehat{H}_k \|d^k\|^2 h_k\big).
    \]
    Since $h_k \le G_k / (2 \widehat{H}_k \|d^k\|^2)$, we have $\widehat{H}_k \|d^k\|^2 h_k \le G_k / 2$ (trivially if $\widehat{H}_k = 0$), and hence
    \[
        f(x^k) - f(x^{k+1}) \ge \frac{1}{2} h_k G_k = \min\left\{\frac{G_k}{2},\; \frac{G_k^2}{4 \widehat{H}_k \|d^k\|^2},\; \frac{G_k}{2 H_1 D \|d^k\|}\right\},
    \]
    establishing the first inequality in~\eqref{eq:nc_descent_exact} and monotonicity. Using $\|d^k\| \le D$, the first fraction is at least $\frac{G_k^2}{4(H_0 + H_1 G_k)D^2}$, and when $H_1 > 0$ the second fraction satisfies
    \[
        \frac{G_k}{2 H_1 D \|d^k\|} \ge \frac{G_k}{2 H_1 D^2} = \frac{2 G_k^2}{4 H_1 G_k D^2} > \frac{G_k^2}{4(H_0 + H_1 G_k) D^2},
    \]
    so the second branch is dominated by the first, yielding the second inequality in~\eqref{eq:nc_descent_exact}.
\end{proof}

Summing the per-step decrease~\eqref{eq:nc_descent_exact} yields an $O(1/\sqrt{N})$ convergence bound for the minimum duality gap along the trajectory, in which the gap-dependent constant $H_1$ affects only an $O(1/N)$ term.

\begin{theorem}[Convergence for nonconvex gap-dependent $(H_0, H_1)$-smooth objectives]\label{teo:nonconvex_gap}
    Let $Q \subset \mathbb{R}^n$ be a compact convex set of diameter $D$, and let $f \in C^2(Q)$ be gap-dependent $(H_0, H_1)$-smooth on $Q$ ($H_0, H_1 \ge 0$). Suppose Algorithm~\ref{alg:nonconvex_gap_FW} is run with $\Delta = 0$ for $N \ge 1$ iterations (stopping early only if $G_k = 0$). Setting $\delta_N := \frac{f(x^0) - f^*}{N}$, we have
    \begin{equation}\label{eq:nonconvex_rate_exact}
        \min_{0 \le k < N} G(x^k)
        \le \max\left\{
            2 H_1 D^2 \delta_N + \sqrt{\big(2 H_1 D^2 \delta_N\big)^2 + 4 H_0 D^2 \delta_N},\;
            2 \delta_N
        \right\},
    \end{equation}
    and in particular,
    \begin{equation}\label{eq:nonconvex_rate_simple}
        \min_{0 \le k < N} G(x^k)
        \le \max\left\{
            \frac{4 H_1 D^2 \big(f(x^0) - f^*\big)}{N}
            + 2 \sqrt{\frac{H_0 D^2 \big(f(x^0) - f^*\big)}{N}},\;
            \frac{2 \big(f(x^0) - f^*\big)}{N}
        \right\}.
    \end{equation}
    Consequently, for any tolerance $\Delta > 0$, Algorithm~\ref{alg:nonconvex_gap_FW} returns a point $x^k$ with $G(x^k) \le \Delta$ after at most
    \begin{equation}\label{eq:nonconvex_complexity}
        N \le 1 + \max\left\{
            \frac{4 (H_0 + H_1 \Delta) D^2 \big(f(x^0) - f^*\big)}{\Delta^2},\;
            \frac{2 \big(f(x^0) - f^*\big)}{\Delta}
        \right\}
    \end{equation}
    iterations (equivalently, $\min_{0 \le k < N} G(x^k) \le \Delta$ holds whenever $N$ is at least the maximum in~\eqref{eq:nonconvex_complexity}).
\end{theorem}
\begin{proof}
    Let $G_{\min}^{(N)} := \min_{0 \le k < N} G(x^k)$. If $D = 0$ or $G_{\min}^{(N)} = 0$ (including early termination at $G_k = 0$), then~\eqref{eq:nonconvex_rate_exact} holds trivially. Assume $D > 0$ and $G_{\min}^{(N)} > 0$, so all $N$ iterations execute with $G_k \ge G_{\min}^{(N)} > 0$.

    Define $\Psi(t) := \min\!\left\{\frac{t^2}{4(H_0 + H_1 t) D^2},\, \frac{t}{2}\right\}$ for $t > 0$ (with the first fraction equal to $+\infty$ if $H_0 = H_1 = 0$). Since
    \[
        \frac{d}{dt}\left(\frac{t^2}{H_0 + H_1 t}\right) = \frac{2 H_0 t + H_1 t^2}{(H_0 + H_1 t)^2} > 0
        \qquad (t > 0,\; H_0 + H_1 > 0),
    \]
    the function $\Psi$ is strictly increasing on $(0, \infty)$. By Lemma~\ref{lem:nonconvex_descent}, every iteration $k \in \{0, \ldots, N - 1\}$ satisfies
    \[
        f(x^k) - f(x^{k+1}) \ge \Psi(G_k) \ge \Psi\big(G_{\min}^{(N)}\big).
    \]
    Summing over $k = 0, \ldots, N - 1$ and using $f(x^N) \ge f^*$ gives $N \Psi(G_{\min}^{(N)}) \le f(x^0) - f^*$, i.e.,
    \begin{equation}\label{eq:nc_telescope}
        \min\left\{\frac{\big(G_{\min}^{(N)}\big)^2}{4\big(H_0 + H_1 G_{\min}^{(N)}\big) D^2},\; \frac{G_{\min}^{(N)}}{2}\right\} \le \delta_N.
    \end{equation}
    If the minimum is attained by $G_{\min}^{(N)} / 2$, then $G_{\min}^{(N)} \le 2 \delta_N$. Otherwise, $H_0 + H_1 > 0$ and
    \[
        \big(G_{\min}^{(N)}\big)^2 - 4 H_1 D^2 \delta_N\, G_{\min}^{(N)} - 4 H_0 D^2 \delta_N \le 0.
    \]
    Since $G_{\min}^{(N)} > 0$ and the product of the roots is $-4 H_0 D^2 \delta_N \le 0$, $G_{\min}^{(N)}$ cannot exceed the larger root $2 H_1 D^2 \delta_N + \sqrt{(2 H_1 D^2 \delta_N)^2 + 4 H_0 D^2 \delta_N}$. Combining both cases yields~\eqref{eq:nonconvex_rate_exact}, and applying $\sqrt{a^2 + b^2} \le a + b$ ($a, b \ge 0$) gives~\eqref{eq:nonconvex_rate_simple}.

    Finally, if the stopping rule $G_k \le \Delta$ has not triggered for $k = 0, \ldots, M - 1$ ($M \ge 1$), then $G_{\min}^{(M)} > \Delta$, so~\eqref{eq:nc_telescope} and the strict monotonicity of $\Psi$ imply
    \[
        \min\left\{\frac{\Delta^2}{4(H_0 + H_1 \Delta) D^2},\; \frac{\Delta}{2}\right\} < \frac{f(x^0) - f^*}{M},
    \]
    which rearranges to $M < \max\left\{\frac{4(H_0 + H_1 \Delta) D^2 (f(x^0) - f^*)}{\Delta^2},\, \frac{2(f(x^0) - f^*)}{\Delta}\right\}$. Thus termination with $G_k \le \Delta$ occurs within the iteration count~\eqref{eq:nonconvex_complexity}.
\end{proof}

Replacing the global diameter $D$ in the step-direction norm bound $\|d^k\| \le D$ by the observed trajectory maximum $D_{\max}^{(N)} := \max_{0 \le k < N} \|d^k\|$ yields an a posteriori refinement of Theorem~\ref{teo:nonconvex_gap}.

\begin{corollary}[A posteriori trajectory-based bound]\label{cor:nonconvex_traj}
    Under the assumptions of Theorem~\ref{teo:nonconvex_gap}, let $D_{\max}^{(N)} := \max_{0 \le k < N} \|d^k\| \le D$ and $\delta_N := \frac{f(x^0) - f^*}{N}$. Then for every $N \ge 1$,
    \begin{equation}\label{eq:nonconvex_traj_bound}
        \begin{aligned}
            \min_{0 \le k < N} G(x^k)
            \le \max\bigg\{
                &2 H_1 \big(D_{\max}^{(N)}\big)^2 \delta_N
                + \sqrt{\Big(2 H_1 \big(D_{\max}^{(N)}\big)^2 \delta_N\Big)^2 + 4 H_0 \big(D_{\max}^{(N)}\big)^2 \delta_N}, \\
                &2 H_1 D D_{\max}^{(N)} \delta_N,\;
                2 \delta_N
            \bigg\}.
        \end{aligned}
    \end{equation}
    The right-hand side of~\eqref{eq:nonconvex_traj_bound} never exceeds that of~\eqref{eq:nonconvex_rate_exact}.
\end{corollary}
\begin{proof}
    If $D_{\max}^{(N)} = 0$ or $G_{\min}^{(N)} = 0$, then $G_{\min}^{(N)} = 0$ and~\eqref{eq:nonconvex_traj_bound} holds trivially. Otherwise, $\|d^k\| \le D_{\max}^{(N)}$ for all $k < N$, so the first inequality in~\eqref{eq:nc_descent_exact} gives
    \[
        f(x^k) - f(x^{k+1})
        \ge \min\left\{\frac{G_k^2}{4(H_0 + H_1 G_k)(D_{\max}^{(N)})^2},\; \frac{G_k}{2 H_1 D D_{\max}^{(N)}},\; \frac{G_k}{2}\right\}.
    \]
    All three branches are increasing in $G_k > 0$. Replacing $G_k$ by $G_{\min}^{(N)}$, summing over $k = 0, \ldots, N - 1$, and solving each branch for $G_{\min}^{(N)}$ as in the proof of Theorem~\ref{teo:nonconvex_gap} yields~\eqref{eq:nonconvex_traj_bound}. Since $D_{\max}^{(N)} \le D$, the first branch of~\eqref{eq:nonconvex_traj_bound} is bounded by the first branch of~\eqref{eq:nonconvex_rate_exact}, and the second branch satisfies $2 H_1 D D_{\max}^{(N)} \delta_N \le 2 H_1 D^2 \delta_N$, which is also bounded by the first branch of~\eqref{eq:nonconvex_rate_exact}.
\end{proof}

\begin{remark}[Comparison with $L$-smooth nonconvex bounds]\label{rem:nonconvex_lj}
    When $H_1 = 0$, Lemma~\ref{lem:gap_quadratic_bound} holds with coefficient $1/2$ in place of $1$, and~\eqref{eq:nonconvex_rate_exact} recovers the $O(1/\sqrt{N})$ rate of~\cite[Theorem~1]{lacoste:2016} for $L$-smooth nonconvex objectives (with $H_0 D^2$ playing the role of the curvature constant $C_f = L D^2$). When $H_1 > 0$, enforcing the local displacement bound $H_1 D \|x^{k+1} - x^k\| \le 1$ avoids both a global Lipschitz constant $L$ (as in $C_f = L D^2$) and any exponential factor $e^{H_1 D^2}$. In the classical $L$-smooth bound $\min_{0 \le k < N} G(x^k) \le \max\{2(f(x^0) - f^*),\, L D^2\} / \sqrt{N}$ of~\cite[Theorem~1]{lacoste:2016}, the global constant $L$ multiplies the leading $O(1/\sqrt{N})$ term. In~\eqref{eq:nonconvex_rate_simple}, by contrast, $H_0$ and $H_1$ separate: $H_1$ enters only an $O(1/N)$ term, while the leading $O(1/\sqrt{N})$ term depends only on $H_0$. Therefore, when $H_0 = 0$ or $H_0 \approx 0$ (and more generally when $H_0 \ll L$, as in Example~\ref{ex:nonconvex_quartic} for large $R$), inequality~\eqref{eq:nonconvex_rate_simple} improves on the $L$-smooth bound of~\cite{lacoste:2016}; in particular, for $H_0 = 0$ the $O(1/\sqrt{N})$ term vanishes and the rate becomes $O(1/N)$:
    \[
        \min_{0 \le k < N} G(x^k) \le \frac{\max\{4 H_1 D^2,\, 2\}\big(f(x^0) - f^*\big)}{N}.
    \]
\end{remark}

\section{Numerical Experiments}\label{sec:experiments}

We evaluate Algorithms~\ref{alg:H0H1_FW} and~\ref{alg:nonconvex_gap_FW} on convex logistic regression~\eqref{eq:logreg_example} over the unit Euclidean ball $Q = \{x \in \mathbb{R}^n : \|x\| \le 1\}$, a strongly convex compact set of diameter $D = 2$. In both the unregularized (boundary optimum) and $\ell_2$-regularized (interior optimum) settings, we also examine how adding the displacement cap $1 / (H_1 D \|d^k\|)$ in~\eqref{eq:step_size_nonconvex} changes the behavior of the method compared with the uncapped short step~\eqref{eq:step_size_gap_explicit} at $\gamma = 1$. Experiments on nonconvex problems such as symmetric low-rank matrix factorization are left for future work. All experiments are implemented in Python~3.12 with NumPy.\footnote{Source code: \url{https://github.com/geaden/research/tree/main/fw_H0_H1_smoothness}.}

Following~\cite{vyguzov:2026, denisov:2026}, we set $m = n = 250$ and generate a nonsingular feature matrix $A \in [-1, 1]^{n \times n}$ and labels $y \in \{-1, 1\}^n$ with a fixed random seed, starting from $x^0 = 0$ ($f(x^0) = \ln 2 \approx 0.6931$). Reference minima $f^*$ are computed via accelerated projected gradient (FISTA) run for $2 \cdot 10^4$ iterations. All Frank--Wolfe variants are run for $N = 300$ iterations: Algorithm~\ref{alg:H0H1_FW} with step~\eqref{eq:step_size_gap_explicit} ($\gamma = 1$), Algorithm~\ref{alg:nonconvex_gap_FW} with capped step~\eqref{eq:step_size_nonconvex}, the $(L_0, L_1)$-smooth Frank--Wolfe method~\eqref{eq:step_L0L1_ref}~\cite{vyguzov:2026}, and classical Frank--Wolfe with $h_k = 2 / (k + 2)$. We test both regimes of Section~\ref{sec:complexity}:
\begin{enumerate}[label=(\alph*)]
    \item \emph{Unregularized logistic regression ($\mu = 0$, boundary optimum):} Here $\|x^*\| = 1$, $\|\nabla f(x^*)\| \approx 0.123$, and $f^* \approx 0.531126$. We set $H_0 = L_0 = L = \frac{\|A\|^2}{4n} \approx 0.22$ and $H_1 = L_1 = \max_{1 \le i \le n} \|a_i\| \approx 9.42$, matching the $(L_0, L_1)$-smoothness parameters of~\cite{vyguzov:2026, denisov:2026} for a direct comparison (condition~\eqref{eq:H0H1_def} holds on $Q$ because $H_0 = L$ already bounds $\|\nabla^2 f(x)\|$ uniformly).
    \item \emph{$\ell_2$-regularized logistic regression ($\mu = 0.2$, interior optimum):} Adding $\frac{\mu}{2}\|x\|^2$ makes $f$ $\mu$-strongly convex (hence $\mu$-PL with $\mu = 0.2$) and moves the minimizer into the interior of the unit ball: $\|x^*\| \approx 0.713$ ($r = 1 - \|x^*\| \approx 0.287$), $\|\nabla f(x^*)\| < 10^{-16}$, and $f^* \approx 0.620017$. The curvature parameters are shifted to $H_0 = L_0 = L + \mu \approx 0.42$ with $H_1 = L_1 \approx 9.42$.
\end{enumerate}

\begin{figure}[htbp]
    \centering
    \resizebox{0.96\linewidth}{!}{\input{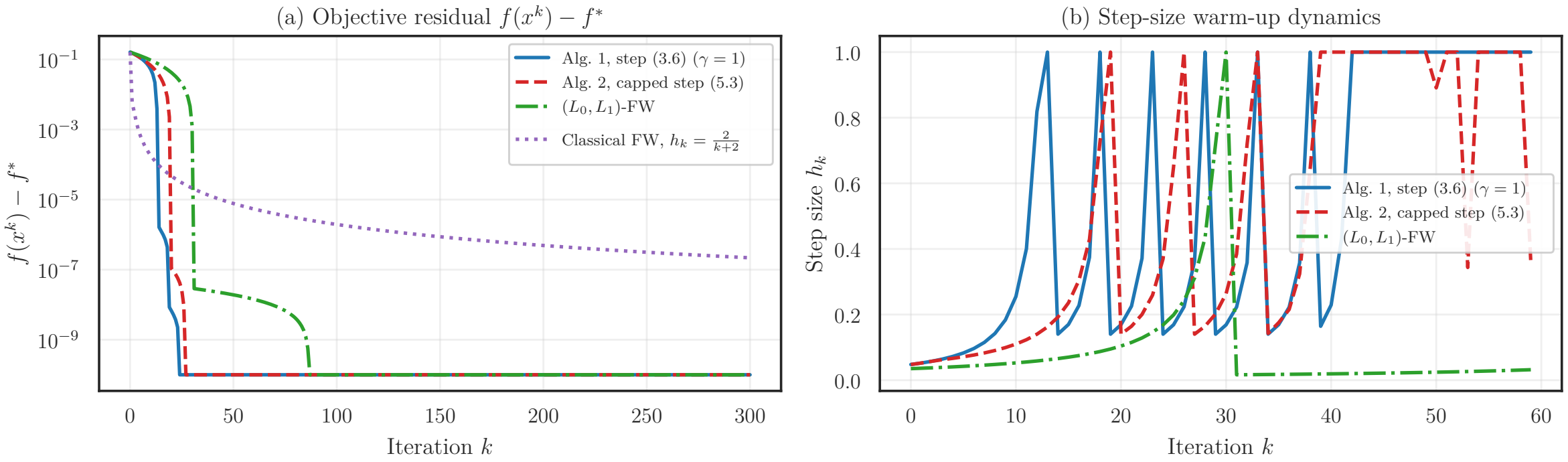}}
    \caption{Unregularized logistic regression on the unit $\ell_2$-ball (boundary optimum, $\mu = 0$): (a) objective residual $f(x^k) - f^*$ for Algorithm~\ref{alg:H0H1_FW} (step~\eqref{eq:step_size_gap_explicit}, $\gamma = 1$), Algorithm~\ref{alg:nonconvex_gap_FW} (capped step~\eqref{eq:step_size_nonconvex}), $(L_0, L_1)$-smooth FW, and classical FW ($h_k = \frac{2}{k+2}$); (b) step-size warm-up dynamics.}
    \label{fig:comparison_warmup}
\end{figure}

Figure~\ref{fig:comparison_warmup} shows the boundary-optimum results. In Figure~\ref{fig:comparison_warmup}a, Algorithm~\ref{alg:H0H1_FW} ($\gamma = 1$) converges linearly and reaches the numerical floor $10^{-10}$ in $24$ iterations ($T_1 = 12$ large-gap, $T_2 = 92$ small-gap, $T_3 = 196$ full steps over $N = 300$), compared with $87$ iterations for $(L_0, L_1)$-smooth FW and a final residual of $2.18 \cdot 10^{-7}$ at $k = 300$ for classical FW. Algorithm~\ref{alg:H0H1_FW} outperforms $(L_0, L_1)$-smooth FW because step~\eqref{eq:step_size_gap_explicit} avoids the factor $e$ and because $G_k \to 0$ whereas $\|\nabla f(x^k)\|$ stays bounded below by $\|\nabla f(x^*)\| \approx 0.123$ (as noted in Remark~\ref{rem:boundary_L0L1_comparison}). On this problem, the uncapped step~\eqref{eq:step_size_gap_explicit} reaches $\max_k H_1 D \|x^{k+1} - x^k\| \approx 2.762 > 1$ during the boundary-approach iterations where $\|d^k\| < D / 2 = 1$ while $H_1 G_k \ge H_0$. Adding the displacement cap in~\eqref{eq:step_size_nonconvex} (Algorithm~\ref{alg:nonconvex_gap_FW}) activates on $16$ early iterations, holding $H_1 D \|x^{k+1} - x^k\| \le 1$ throughout; as seen in Figure~\ref{fig:comparison_warmup}b, this delays the first full step from $k = 13$ to $k = 19$ and shifts arrival at $10^{-10}$ by only $3$ iterations (from $24$ to $27$, with $T_1 = 16$, $T_2 = 114$, $T_3 = 170$), still more than three times faster than $(L_0, L_1)$-smooth FW.

\begin{figure}[htbp]
    \centering
    \resizebox{0.62\linewidth}{!}{\input{images/denisov2.pgf}}
    \caption{Objective residual $f(x^k) - f^*$ on $\ell_2$-regularized logistic regression over the unit $\ell_2$-ball ($\mu = 0.2$, interior optimum $\|x^*\| \approx 0.713$, $\nabla f(x^*) = 0$) for Algorithm~\ref{alg:H0H1_FW} (step~\eqref{eq:step_size_gap_explicit}, $\gamma = 1$), Algorithm~\ref{alg:nonconvex_gap_FW} (capped step~\eqref{eq:step_size_nonconvex}), $(L_0, L_1)$-smooth FW, and classical FW ($h_k = \frac{2}{k+2}$).}
    \label{fig:interior_optimum}
\end{figure}
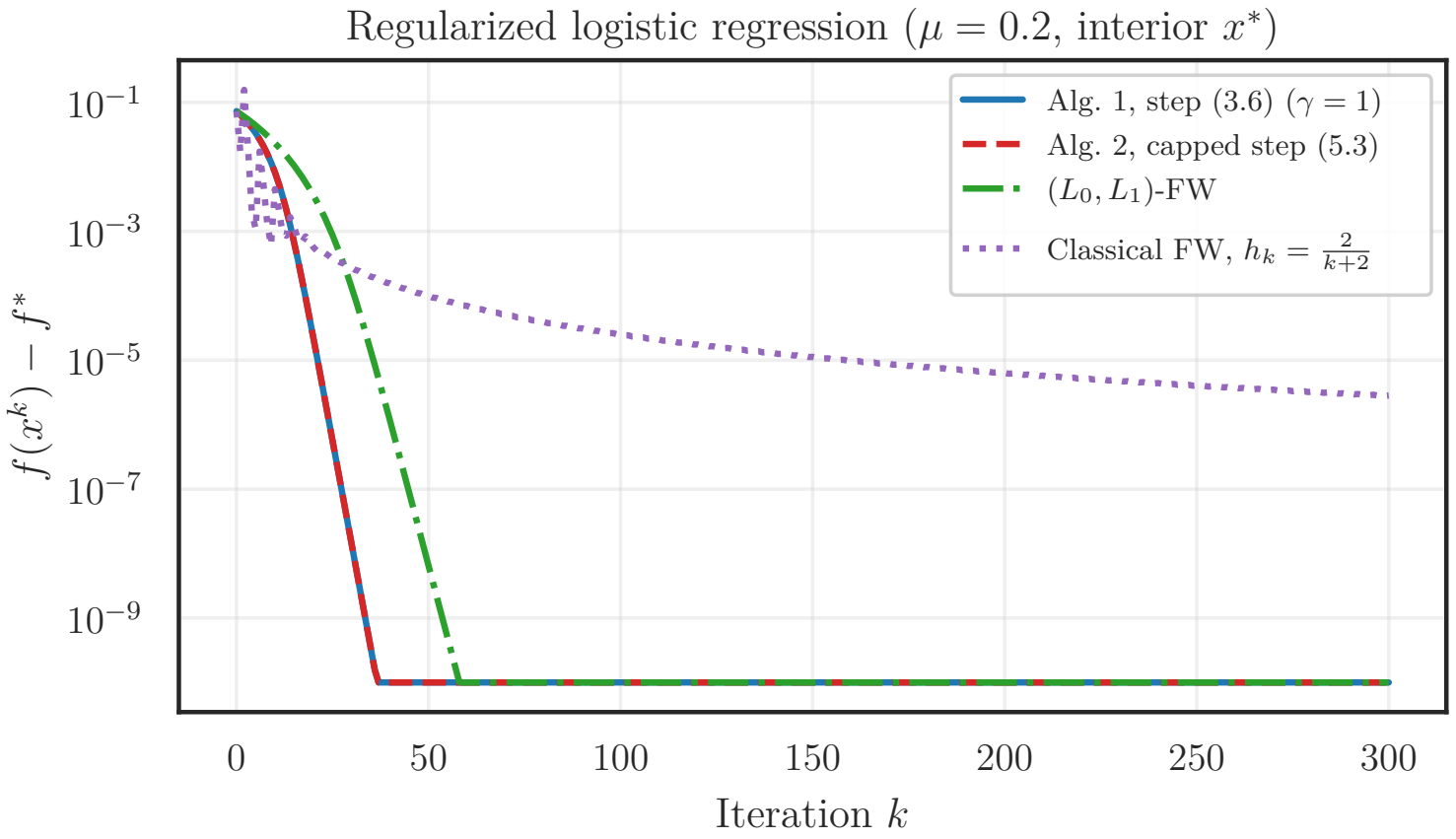

Figure~\ref{fig:interior_optimum} displays the interior-optimum experiment ($\mu = 0.2$, $\nabla f(x^*) = 0$). Consistent with Theorem~\ref{teo:interior_pl} and Remark~\ref{rem:interior_strong_convex_set}, Algorithm~\ref{alg:H0H1_FW} converges linearly despite the vanishing gradient at $x^*$, reaching $10^{-10}$ in $37$ iterations ($T_1 = 10$, $T_2 = 290$, $T_3 = 0$), ahead of $(L_0, L_1)$-smooth FW ($59$ iterations) and classical FW ($2.83 \cdot 10^{-6}$ at $k = 300$). Because $x^*$ lies in the interior of $Q$, full steps are never taken ($T_3 = 0$), $h_k$ warms up from $0.044$ to a peak of $0.083$, and $\max_k H_1 D \|x^{k+1} - x^k\| \approx 0.925 < 1$; hence the displacement cap in~\eqref{eq:step_size_nonconvex} never activates and Algorithms~\ref{alg:H0H1_FW} and~\ref{alg:nonconvex_gap_FW} produce identical trajectories. Across both logistic regression settings, the displacement cap in~\eqref{eq:step_size_nonconvex} either remains inactive or activates briefly on early iterations when $\|d^k\| < D / 2$, enforcing Lemma~\ref{lem:gap_quadratic_bound} with minimal overhead in convergence speed.

\section{Conclusion}\label{sec:conclusion}

We analyzed a conditional gradient method for minimizing $(H_0, H_1)$-smooth objectives over compact convex sets without knowing the optimal value $f^*$. For $\gamma$-quasar-convex functions, bounding the objective residual by the Frank--Wolfe duality gap via $f(x^k) - f^* \le \gamma^{-1} G_k$ removes $f^*$ from the local curvature estimate $\widehat{H}_k = H_0 + \gamma^{-1} H_1 G_k$. Minimizing the local quadratic upper bound of~\cite[Lemma~7]{vaswani:2026} yields a short step size without the factor $e$ that automatically satisfies the displacement radius $H_1 \|x^{k+1} - x^k\|^2 \le 1$ and produces linear convergence regardless of convexity. Separating fractional steps into the large-gap regime ($G_k \ge \gamma H_0 / H_1$) and the small-gap regime ($G_k < \gamma H_0 / H_1$), alongside full steps ($h_k = 1$), yields global linear convergence both for boundary optima on $\lambda$-strongly convex sets with a positive gradient lower bound and for interior optima on arbitrary compact convex sets under the Polyak--\L{}ojasiewicz condition (covering, in particular, strongly quasar-convex objectives), while in the large-gap regime $\gamma$-quasar-convexity alone gives linear decrease depending only on the set diameter $D$. For general nonconvex objectives without quasar-convexity, replacing the objective residual by the duality gap in the Hessian bound defines gap-dependent $(H_0, H_1)$-smoothness; because $G(x)$ no longer bounds $f(x) - f^*$, we establish a separate local quadratic upper bound without the factor $e$ under $H_1 D \|y - x\| \le 1$. Capping the short step size~\eqref{eq:step_size_gap_explicit} ($\gamma = 1$) by $1 / (H_1 D \|d^k\|)$ enforces this displacement bound at every step and yields an $O(1/\sqrt{N})$ rate for $\min_{0 \le k < N} G(x^k)$ in which $H_1$ affects only an $O(1/N)$ term (improving to $O(1/N)$ when $H_0 = 0$), along with an a posteriori trajectory-based bound. Numerical experiments on unregularized and $\ell_2$-regularized logistic regression confirm the theoretical linear rates and show that the displacement cap enforces Lemma~\ref{lem:gap_quadratic_bound} with minimal impact on practical convergence speed.

\section*{Disclosure on the Use of AI Agents}

The original research idea, problem formulation, and mathematical approach belong to the authors. AI agents powered by Claude (Anthropic) and Gemini (Google), accessed through coding-agent workflows (Cline and Cursor), were used to assist in drafting and editing the manuscript text and in implementing and running the numerical experiments. All mathematical statements, proofs, references, and experimental results were independently reviewed and verified by the authors.

\end{document}

%% file: images/denisov2.pgf
\begingroup%
\makeatletter%
\begin{pgfpicture}%
\pgfpathrectangle{\pgfpointorigin}{\pgfqpoint{6.000000in}{3.600000in}}%
\pgfusepath{use as bounding box, clip}%
\begin{pgfscope}%
\pgfsetbuttcap%
\pgfsetmiterjoin%
\definecolor{currentfill}{rgb}{1.000000,1.000000,1.000000}%
\pgfsetfillcolor{currentfill}%
\pgfsetlinewidth{0.000000pt}%
\definecolor{currentstroke}{rgb}{1.000000,1.000000,1.000000}%
\pgfsetstrokecolor{currentstroke}%
\pgfsetdash{}{0pt}%
\pgfpathmoveto{\pgfqpoint{0.000000in}{0.000000in}}%
\pgfpathlineto{\pgfqpoint{6.000000in}{0.000000in}}%
\pgfpathlineto{\pgfqpoint{6.000000in}{3.600000in}}%
\pgfpathlineto{\pgfqpoint{0.000000in}{3.600000in}}%
\pgfpathlineto{\pgfqpoint{0.000000in}{0.000000in}}%
\pgfpathclose%
\pgfusepath{fill}%
\end{pgfscope}%
\begin{pgfscope}%
\pgfsetbuttcap%
\pgfsetmiterjoin%
\definecolor{currentfill}{rgb}{1.000000,1.000000,1.000000}%
\pgfsetfillcolor{currentfill}%
\pgfsetlinewidth{0.000000pt}%
\definecolor{currentstroke}{rgb}{0.000000,0.000000,0.000000}%
\pgfsetstrokecolor{currentstroke}%
\pgfsetstrokeopacity{0.000000}%
\pgfsetdash{}{0pt}%
\pgfpathmoveto{\pgfqpoint{0.850021in}{0.661649in}}%
\pgfpathlineto{\pgfqpoint{5.835000in}{0.661649in}}%
\pgfpathlineto{\pgfqpoint{5.835000in}{3.225039in}}%
\pgfpathlineto{\pgfqpoint{0.850021in}{3.225039in}}%
\pgfpathlineto{\pgfqpoint{0.850021in}{0.661649in}}%
\pgfpathclose%
\pgfusepath{fill}%
\end{pgfscope}%
\begin{pgfscope}%
\pgfpathrectangle{\pgfqpoint{0.850021in}{0.661649in}}{\pgfqpoint{4.984979in}{2.563390in}}%
\pgfusepath{clip}%
\pgfsetroundcap%
\pgfsetroundjoin%
\pgfsetlinewidth{1.003750pt}%
\definecolor{currentstroke}{rgb}{0.800000,0.800000,0.800000}%
\pgfsetstrokecolor{currentstroke}%
\pgfsetstrokeopacity{0.300000}%
\pgfsetdash{}{0pt}%
\pgfpathmoveto{\pgfqpoint{1.076611in}{0.661649in}}%
\pgfpathlineto{\pgfqpoint{1.076611in}{3.225039in}}%
\pgfusepath{stroke}%
\end{pgfscope}%
\begin{pgfscope}%
\definecolor{textcolor}{rgb}{0.150000,0.150000,0.150000}%
\pgfsetstrokecolor{textcolor}%
\pgfsetfillcolor{textcolor}%
\pgftext[x=1.076611in,y=0.529705in,,top]{\color{textcolor}{\fontsize{11.000000}{13.200000}\selectfont\catcode`\^=\active\def^{\ifmmode\sp\else\^{}\fi}\catcode`\%=\active\def
\end{pgfscope}%
\begin{pgfscope}%
\pgfpathrectangle{\pgfqpoint{0.850021in}{0.661649in}}{\pgfqpoint{4.984979in}{2.563390in}}%
\pgfusepath{clip}%
\pgfsetroundcap%
\pgfsetroundjoin%
\pgfsetlinewidth{1.003750pt}%
\definecolor{currentstroke}{rgb}{0.800000,0.800000,0.800000}%
\pgfsetstrokecolor{currentstroke}%
\pgfsetstrokeopacity{0.300000}%
\pgfsetdash{}{0pt}%
\pgfpathmoveto{\pgfqpoint{1.831911in}{0.661649in}}%
\pgfpathlineto{\pgfqpoint{1.831911in}{3.225039in}}%
\pgfusepath{stroke}%
\end{pgfscope}%
\begin{pgfscope}%
\definecolor{textcolor}{rgb}{0.150000,0.150000,0.150000}%
\pgfsetstrokecolor{textcolor}%
\pgfsetfillcolor{textcolor}%
\pgftext[x=1.831911in,y=0.529705in,,top]{\color{textcolor}{\fontsize{11.000000}{13.200000}\selectfont\catcode`\^=\active\def^{\ifmmode\sp\else\^{}\fi}\catcode`\%=\active\def
\end{pgfscope}%
\begin{pgfscope}%
\pgfpathrectangle{\pgfqpoint{0.850021in}{0.661649in}}{\pgfqpoint{4.984979in}{2.563390in}}%
\pgfusepath{clip}%
\pgfsetroundcap%
\pgfsetroundjoin%
\pgfsetlinewidth{1.003750pt}%
\definecolor{currentstroke}{rgb}{0.800000,0.800000,0.800000}%
\pgfsetstrokecolor{currentstroke}%
\pgfsetstrokeopacity{0.300000}%
\pgfsetdash{}{0pt}%
\pgfpathmoveto{\pgfqpoint{2.587211in}{0.661649in}}%
\pgfpathlineto{\pgfqpoint{2.587211in}{3.225039in}}%
\pgfusepath{stroke}%
\end{pgfscope}%
\begin{pgfscope}%
\definecolor{textcolor}{rgb}{0.150000,0.150000,0.150000}%
\pgfsetstrokecolor{textcolor}%
\pgfsetfillcolor{textcolor}%
\pgftext[x=2.587211in,y=0.529705in,,top]{\color{textcolor}{\fontsize{11.000000}{13.200000}\selectfont\catcode`\^=\active\def^{\ifmmode\sp\else\^{}\fi}\catcode`\%=\active\def
\end{pgfscope}%
\begin{pgfscope}%
\pgfpathrectangle{\pgfqpoint{0.850021in}{0.661649in}}{\pgfqpoint{4.984979in}{2.563390in}}%
\pgfusepath{clip}%
\pgfsetroundcap%
\pgfsetroundjoin%
\pgfsetlinewidth{1.003750pt}%
\definecolor{currentstroke}{rgb}{0.800000,0.800000,0.800000}%
\pgfsetstrokecolor{currentstroke}%
\pgfsetstrokeopacity{0.300000}%
\pgfsetdash{}{0pt}%
\pgfpathmoveto{\pgfqpoint{3.342511in}{0.661649in}}%
\pgfpathlineto{\pgfqpoint{3.342511in}{3.225039in}}%
\pgfusepath{stroke}%
\end{pgfscope}%
\begin{pgfscope}%
\definecolor{textcolor}{rgb}{0.150000,0.150000,0.150000}%
\pgfsetstrokecolor{textcolor}%
\pgfsetfillcolor{textcolor}%
\pgftext[x=3.342511in,y=0.529705in,,top]{\color{textcolor}{\fontsize{11.000000}{13.200000}\selectfont\catcode`\^=\active\def^{\ifmmode\sp\else\^{}\fi}\catcode`\%=\active\def
\end{pgfscope}%
\begin{pgfscope}%
\pgfpathrectangle{\pgfqpoint{0.850021in}{0.661649in}}{\pgfqpoint{4.984979in}{2.563390in}}%
\pgfusepath{clip}%
\pgfsetroundcap%
\pgfsetroundjoin%
\pgfsetlinewidth{1.003750pt}%
\definecolor{currentstroke}{rgb}{0.800000,0.800000,0.800000}%
\pgfsetstrokecolor{currentstroke}%
\pgfsetstrokeopacity{0.300000}%
\pgfsetdash{}{0pt}%
\pgfpathmoveto{\pgfqpoint{4.097810in}{0.661649in}}%
\pgfpathlineto{\pgfqpoint{4.097810in}{3.225039in}}%
\pgfusepath{stroke}%
\end{pgfscope}%
\begin{pgfscope}%
\definecolor{textcolor}{rgb}{0.150000,0.150000,0.150000}%
\pgfsetstrokecolor{textcolor}%
\pgfsetfillcolor{textcolor}%
\pgftext[x=4.097810in,y=0.529705in,,top]{\color{textcolor}{\fontsize{11.000000}{13.200000}\selectfont\catcode`\^=\active\def^{\ifmmode\sp\else\^{}\fi}\catcode`\%=\active\def
\end{pgfscope}%
\begin{pgfscope}%
\pgfpathrectangle{\pgfqpoint{0.850021in}{0.661649in}}{\pgfqpoint{4.984979in}{2.563390in}}%
\pgfusepath{clip}%
\pgfsetroundcap%
\pgfsetroundjoin%
\pgfsetlinewidth{1.003750pt}%
\definecolor{currentstroke}{rgb}{0.800000,0.800000,0.800000}%
\pgfsetstrokecolor{currentstroke}%
\pgfsetstrokeopacity{0.300000}%
\pgfsetdash{}{0pt}%
\pgfpathmoveto{\pgfqpoint{4.853110in}{0.661649in}}%
\pgfpathlineto{\pgfqpoint{4.853110in}{3.225039in}}%
\pgfusepath{stroke}%
\end{pgfscope}%
\begin{pgfscope}%
\definecolor{textcolor}{rgb}{0.150000,0.150000,0.150000}%
\pgfsetstrokecolor{textcolor}%
\pgfsetfillcolor{textcolor}%
\pgftext[x=4.853110in,y=0.529705in,,top]{\color{textcolor}{\fontsize{11.000000}{13.200000}\selectfont\catcode`\^=\active\def^{\ifmmode\sp\else\^{}\fi}\catcode`\%=\active\def
\end{pgfscope}%
\begin{pgfscope}%
\pgfpathrectangle{\pgfqpoint{0.850021in}{0.661649in}}{\pgfqpoint{4.984979in}{2.563390in}}%
\pgfusepath{clip}%
\pgfsetroundcap%
\pgfsetroundjoin%
\pgfsetlinewidth{1.003750pt}%
\definecolor{currentstroke}{rgb}{0.800000,0.800000,0.800000}%
\pgfsetstrokecolor{currentstroke}%
\pgfsetstrokeopacity{0.300000}%
\pgfsetdash{}{0pt}%
\pgfpathmoveto{\pgfqpoint{5.608410in}{0.661649in}}%
\pgfpathlineto{\pgfqpoint{5.608410in}{3.225039in}}%
\pgfusepath{stroke}%
\end{pgfscope}%
\begin{pgfscope}%
\definecolor{textcolor}{rgb}{0.150000,0.150000,0.150000}%
\pgfsetstrokecolor{textcolor}%
\pgfsetfillcolor{textcolor}%
\pgftext[x=5.608410in,y=0.529705in,,top]{\color{textcolor}{\fontsize{11.000000}{13.200000}\selectfont\catcode`\^=\active\def^{\ifmmode\sp\else\^{}\fi}\catcode`\%=\active\def
\end{pgfscope}%
\begin{pgfscope}%
\definecolor{textcolor}{rgb}{0.150000,0.150000,0.150000}%
\pgfsetstrokecolor{textcolor}%
\pgfsetfillcolor{textcolor}%
\pgftext[x=3.342511in,y=0.326295in,,top]{\color{textcolor}{\fontsize{12.000000}{14.400000}\selectfont\catcode`\^=\active\def^{\ifmmode\sp\else\^{}\fi}\catcode`\%=\active\def
\end{pgfscope}%
\begin{pgfscope}%
\pgfpathrectangle{\pgfqpoint{0.850021in}{0.661649in}}{\pgfqpoint{4.984979in}{2.563390in}}%
\pgfusepath{clip}%
\pgfsetroundcap%
\pgfsetroundjoin%
\pgfsetlinewidth{1.003750pt}%
\definecolor{currentstroke}{rgb}{0.800000,0.800000,0.800000}%
\pgfsetstrokecolor{currentstroke}%
\pgfsetstrokeopacity{0.300000}%
\pgfsetdash{}{0pt}%
\pgfpathmoveto{\pgfqpoint{0.850021in}{1.031623in}}%
\pgfpathlineto{\pgfqpoint{5.835000in}{1.031623in}}%
\pgfusepath{stroke}%
\end{pgfscope}%
\begin{pgfscope}%
\definecolor{textcolor}{rgb}{0.150000,0.150000,0.150000}%
\pgfsetstrokecolor{textcolor}%
\pgfsetfillcolor{textcolor}%
\pgftext[x=0.408198in, y=0.973585in, left, base]{\color{textcolor}{\fontsize{11.000000}{13.200000}\selectfont\catcode`\^=\active\def^{\ifmmode\sp\else\^{}\fi}\catcode`\%=\active\def
\end{pgfscope}%
\begin{pgfscope}%
\pgfpathrectangle{\pgfqpoint{0.850021in}{0.661649in}}{\pgfqpoint{4.984979in}{2.563390in}}%
\pgfusepath{clip}%
\pgfsetroundcap%
\pgfsetroundjoin%
\pgfsetlinewidth{1.003750pt}%
\definecolor{currentstroke}{rgb}{0.800000,0.800000,0.800000}%
\pgfsetstrokecolor{currentstroke}%
\pgfsetstrokeopacity{0.300000}%
\pgfsetdash{}{0pt}%
\pgfpathmoveto{\pgfqpoint{0.850021in}{1.538534in}}%
\pgfpathlineto{\pgfqpoint{5.835000in}{1.538534in}}%
\pgfusepath{stroke}%
\end{pgfscope}%
\begin{pgfscope}%
\definecolor{textcolor}{rgb}{0.150000,0.150000,0.150000}%
\pgfsetstrokecolor{textcolor}%
\pgfsetfillcolor{textcolor}%
\pgftext[x=0.408198in, y=1.480496in, left, base]{\color{textcolor}{\fontsize{11.000000}{13.200000}\selectfont\catcode`\^=\active\def^{\ifmmode\sp\else\^{}\fi}\catcode`\%=\active\def
\end{pgfscope}%
\begin{pgfscope}%
\pgfpathrectangle{\pgfqpoint{0.850021in}{0.661649in}}{\pgfqpoint{4.984979in}{2.563390in}}%
\pgfusepath{clip}%
\pgfsetroundcap%
\pgfsetroundjoin%
\pgfsetlinewidth{1.003750pt}%
\definecolor{currentstroke}{rgb}{0.800000,0.800000,0.800000}%
\pgfsetstrokecolor{currentstroke}%
\pgfsetstrokeopacity{0.300000}%
\pgfsetdash{}{0pt}%
\pgfpathmoveto{\pgfqpoint{0.850021in}{2.045445in}}%
\pgfpathlineto{\pgfqpoint{5.835000in}{2.045445in}}%
\pgfusepath{stroke}%
\end{pgfscope}%
\begin{pgfscope}%
\definecolor{textcolor}{rgb}{0.150000,0.150000,0.150000}%
\pgfsetstrokecolor{textcolor}%
\pgfsetfillcolor{textcolor}%
\pgftext[x=0.408198in, y=1.987407in, left, base]{\color{textcolor}{\fontsize{11.000000}{13.200000}\selectfont\catcode`\^=\active\def^{\ifmmode\sp\else\^{}\fi}\catcode`\%=\active\def
\end{pgfscope}%
\begin{pgfscope}%
\pgfpathrectangle{\pgfqpoint{0.850021in}{0.661649in}}{\pgfqpoint{4.984979in}{2.563390in}}%
\pgfusepath{clip}%
\pgfsetroundcap%
\pgfsetroundjoin%
\pgfsetlinewidth{1.003750pt}%
\definecolor{currentstroke}{rgb}{0.800000,0.800000,0.800000}%
\pgfsetstrokecolor{currentstroke}%
\pgfsetstrokeopacity{0.300000}%
\pgfsetdash{}{0pt}%
\pgfpathmoveto{\pgfqpoint{0.850021in}{2.552356in}}%
\pgfpathlineto{\pgfqpoint{5.835000in}{2.552356in}}%
\pgfusepath{stroke}%
\end{pgfscope}%
\begin{pgfscope}%
\definecolor{textcolor}{rgb}{0.150000,0.150000,0.150000}%
\pgfsetstrokecolor{textcolor}%
\pgfsetfillcolor{textcolor}%
\pgftext[x=0.408198in, y=2.494319in, left, base]{\color{textcolor}{\fontsize{11.000000}{13.200000}\selectfont\catcode`\^=\active\def^{\ifmmode\sp\else\^{}\fi}\catcode`\%=\active\def
\end{pgfscope}%
\begin{pgfscope}%
\pgfpathrectangle{\pgfqpoint{0.850021in}{0.661649in}}{\pgfqpoint{4.984979in}{2.563390in}}%
\pgfusepath{clip}%
\pgfsetroundcap%
\pgfsetroundjoin%
\pgfsetlinewidth{1.003750pt}%
\definecolor{currentstroke}{rgb}{0.800000,0.800000,0.800000}%
\pgfsetstrokecolor{currentstroke}%
\pgfsetstrokeopacity{0.300000}%
\pgfsetdash{}{0pt}%
\pgfpathmoveto{\pgfqpoint{0.850021in}{3.059267in}}%
\pgfpathlineto{\pgfqpoint{5.835000in}{3.059267in}}%
\pgfusepath{stroke}%
\end{pgfscope}%
\begin{pgfscope}%
\definecolor{textcolor}{rgb}{0.150000,0.150000,0.150000}%
\pgfsetstrokecolor{textcolor}%
\pgfsetfillcolor{textcolor}%
\pgftext[x=0.408198in, y=3.001230in, left, base]{\color{textcolor}{\fontsize{11.000000}{13.200000}\selectfont\catcode`\^=\active\def^{\ifmmode\sp\else\^{}\fi}\catcode`\%=\active\def
\end{pgfscope}%
\begin{pgfscope}%
\definecolor{textcolor}{rgb}{0.150000,0.150000,0.150000}%
\pgfsetstrokecolor{textcolor}%
\pgfsetfillcolor{textcolor}%
\pgftext[x=0.352642in,y=1.943344in,,bottom,rotate=90.000000]{\color{textcolor}{\fontsize{12.000000}{14.400000}\selectfont\catcode`\^=\active\def^{\ifmmode\sp\else\^{}\fi}\catcode`\%=\active\def
\end{pgfscope}%
\begin{pgfscope}%
\pgfpathrectangle{\pgfqpoint{0.850021in}{0.661649in}}{\pgfqpoint{4.984979in}{2.563390in}}%
\pgfusepath{clip}%
\pgfsetroundcap%
\pgfsetroundjoin%
\pgfsetlinewidth{1.806750pt}%
\definecolor{currentstroke}{rgb}{0.121569,0.466667,0.705882}%
\pgfsetstrokecolor{currentstroke}%
\pgfsetdash{}{0pt}%
\pgfpathmoveto{\pgfqpoint{1.076611in}{3.024822in}}%
\pgfpathlineto{\pgfqpoint{1.106823in}{2.994959in}}%
\pgfpathlineto{\pgfqpoint{1.121929in}{2.977819in}}%
\pgfpathlineto{\pgfqpoint{1.137035in}{2.958870in}}%
\pgfpathlineto{\pgfqpoint{1.152141in}{2.937794in}}%
\pgfpathlineto{\pgfqpoint{1.167247in}{2.914204in}}%
\pgfpathlineto{\pgfqpoint{1.182353in}{2.887642in}}%
\pgfpathlineto{\pgfqpoint{1.197459in}{2.857574in}}%
\pgfpathlineto{\pgfqpoint{1.212565in}{2.823412in}}%
\pgfpathlineto{\pgfqpoint{1.227671in}{2.784555in}}%
\pgfpathlineto{\pgfqpoint{1.242777in}{2.740474in}}%
\pgfpathlineto{\pgfqpoint{1.257883in}{2.690825in}}%
\pgfpathlineto{\pgfqpoint{1.272989in}{2.635550in}}%
\pgfpathlineto{\pgfqpoint{1.288095in}{2.574911in}}%
\pgfpathlineto{\pgfqpoint{1.318307in}{2.439823in}}%
\pgfpathlineto{\pgfqpoint{1.348519in}{2.291286in}}%
\pgfpathlineto{\pgfqpoint{1.393837in}{2.054987in}}%
\pgfpathlineto{\pgfqpoint{1.484473in}{1.566560in}}%
\pgfpathlineto{\pgfqpoint{1.620427in}{0.827673in}}%
\pgfpathlineto{\pgfqpoint{1.635533in}{0.778167in}}%
\pgfpathlineto{\pgfqpoint{5.608410in}{0.778167in}}%
\pgfpathlineto{\pgfqpoint{5.608410in}{0.778167in}}%
\pgfusepath{stroke}%
\end{pgfscope}%
\begin{pgfscope}%
\pgfpathrectangle{\pgfqpoint{0.850021in}{0.661649in}}{\pgfqpoint{4.984979in}{2.563390in}}%
\pgfusepath{clip}%
\pgfsetbuttcap%
\pgfsetroundjoin%
\pgfsetlinewidth{1.806750pt}%
\definecolor{currentstroke}{rgb}{0.839216,0.152941,0.156863}%
\pgfsetstrokecolor{currentstroke}%
\pgfsetdash{{6.660000pt}{2.880000pt}}{0.000000pt}%
\pgfpathmoveto{\pgfqpoint{1.076611in}{3.024822in}}%
\pgfpathlineto{\pgfqpoint{1.106823in}{2.994959in}}%
\pgfpathlineto{\pgfqpoint{1.121929in}{2.977819in}}%
\pgfpathlineto{\pgfqpoint{1.137035in}{2.958870in}}%
\pgfpathlineto{\pgfqpoint{1.152141in}{2.937794in}}%
\pgfpathlineto{\pgfqpoint{1.167247in}{2.914204in}}%
\pgfpathlineto{\pgfqpoint{1.182353in}{2.887642in}}%
\pgfpathlineto{\pgfqpoint{1.197459in}{2.857574in}}%
\pgfpathlineto{\pgfqpoint{1.212565in}{2.823412in}}%
\pgfpathlineto{\pgfqpoint{1.227671in}{2.784555in}}%
\pgfpathlineto{\pgfqpoint{1.242777in}{2.740474in}}%
\pgfpathlineto{\pgfqpoint{1.257883in}{2.690825in}}%
\pgfpathlineto{\pgfqpoint{1.272989in}{2.635550in}}%
\pgfpathlineto{\pgfqpoint{1.288095in}{2.574911in}}%
\pgfpathlineto{\pgfqpoint{1.318307in}{2.439823in}}%
\pgfpathlineto{\pgfqpoint{1.348519in}{2.291286in}}%
\pgfpathlineto{\pgfqpoint{1.393837in}{2.054987in}}%
\pgfpathlineto{\pgfqpoint{1.484473in}{1.566560in}}%
\pgfpathlineto{\pgfqpoint{1.620427in}{0.827673in}}%
\pgfpathlineto{\pgfqpoint{1.635533in}{0.778167in}}%
\pgfpathlineto{\pgfqpoint{5.608410in}{0.778167in}}%
\pgfpathlineto{\pgfqpoint{5.608410in}{0.778167in}}%
\pgfusepath{stroke}%
\end{pgfscope}%
\begin{pgfscope}%
\pgfpathrectangle{\pgfqpoint{0.850021in}{0.661649in}}{\pgfqpoint{4.984979in}{2.563390in}}%
\pgfusepath{clip}%
\pgfsetbuttcap%
\pgfsetroundjoin%
\pgfsetlinewidth{1.806750pt}%
\definecolor{currentstroke}{rgb}{0.172549,0.627451,0.172549}%
\pgfsetstrokecolor{currentstroke}%
\pgfsetdash{{11.520000pt}{2.880000pt}{1.800000pt}{2.880000pt}}{0.000000pt}%
\pgfpathmoveto{\pgfqpoint{1.076611in}{3.024822in}}%
\pgfpathlineto{\pgfqpoint{1.121929in}{2.992376in}}%
\pgfpathlineto{\pgfqpoint{1.152141in}{2.968533in}}%
\pgfpathlineto{\pgfqpoint{1.182353in}{2.942614in}}%
\pgfpathlineto{\pgfqpoint{1.212565in}{2.914295in}}%
\pgfpathlineto{\pgfqpoint{1.242777in}{2.883187in}}%
\pgfpathlineto{\pgfqpoint{1.272989in}{2.848823in}}%
\pgfpathlineto{\pgfqpoint{1.303201in}{2.810648in}}%
\pgfpathlineto{\pgfqpoint{1.333413in}{2.768016in}}%
\pgfpathlineto{\pgfqpoint{1.363625in}{2.720185in}}%
\pgfpathlineto{\pgfqpoint{1.393837in}{2.666343in}}%
\pgfpathlineto{\pgfqpoint{1.424049in}{2.605646in}}%
\pgfpathlineto{\pgfqpoint{1.454261in}{2.537315in}}%
\pgfpathlineto{\pgfqpoint{1.484473in}{2.460809in}}%
\pgfpathlineto{\pgfqpoint{1.514685in}{2.376045in}}%
\pgfpathlineto{\pgfqpoint{1.544897in}{2.283560in}}%
\pgfpathlineto{\pgfqpoint{1.575109in}{2.184480in}}%
\pgfpathlineto{\pgfqpoint{1.620427in}{2.026676in}}%
\pgfpathlineto{\pgfqpoint{1.680851in}{1.806047in}}%
\pgfpathlineto{\pgfqpoint{1.786593in}{1.409116in}}%
\pgfpathlineto{\pgfqpoint{1.952759in}{0.779595in}}%
\pgfpathlineto{\pgfqpoint{1.967865in}{0.778167in}}%
\pgfpathlineto{\pgfqpoint{5.608410in}{0.778167in}}%
\pgfpathlineto{\pgfqpoint{5.608410in}{0.778167in}}%
\pgfusepath{stroke}%
\end{pgfscope}%
\begin{pgfscope}%
\pgfpathrectangle{\pgfqpoint{0.850021in}{0.661649in}}{\pgfqpoint{4.984979in}{2.563390in}}%
\pgfusepath{clip}%
\pgfsetbuttcap%
\pgfsetroundjoin%
\pgfsetlinewidth{1.806750pt}%
\definecolor{currentstroke}{rgb}{0.580392,0.403922,0.741176}%
\pgfsetstrokecolor{currentstroke}%
\pgfsetdash{{1.800000pt}{2.970000pt}}{0.000000pt}%
\pgfpathmoveto{\pgfqpoint{1.076611in}{3.024822in}}%
\pgfpathlineto{\pgfqpoint{1.091717in}{2.863687in}}%
\pgfpathlineto{\pgfqpoint{1.106823in}{3.108521in}}%
\pgfpathlineto{\pgfqpoint{1.121929in}{2.881868in}}%
\pgfpathlineto{\pgfqpoint{1.137035in}{2.626161in}}%
\pgfpathlineto{\pgfqpoint{1.152141in}{2.560857in}}%
\pgfpathlineto{\pgfqpoint{1.167247in}{2.866005in}}%
\pgfpathlineto{\pgfqpoint{1.182353in}{2.739904in}}%
\pgfpathlineto{\pgfqpoint{1.197459in}{2.583627in}}%
\pgfpathlineto{\pgfqpoint{1.212565in}{2.497046in}}%
\pgfpathlineto{\pgfqpoint{1.227671in}{2.718059in}}%
\pgfpathlineto{\pgfqpoint{1.242777in}{2.639809in}}%
\pgfpathlineto{\pgfqpoint{1.257883in}{2.544365in}}%
\pgfpathlineto{\pgfqpoint{1.272989in}{2.534730in}}%
\pgfpathlineto{\pgfqpoint{1.288095in}{2.607982in}}%
\pgfpathlineto{\pgfqpoint{1.303201in}{2.569800in}}%
\pgfpathlineto{\pgfqpoint{1.318307in}{2.521584in}}%
\pgfpathlineto{\pgfqpoint{1.333413in}{2.508559in}}%
\pgfpathlineto{\pgfqpoint{1.348519in}{2.532277in}}%
\pgfpathlineto{\pgfqpoint{1.363625in}{2.512656in}}%
\pgfpathlineto{\pgfqpoint{1.378731in}{2.489792in}}%
\pgfpathlineto{\pgfqpoint{1.393837in}{2.474805in}}%
\pgfpathlineto{\pgfqpoint{1.408943in}{2.480098in}}%
\pgfpathlineto{\pgfqpoint{1.424049in}{2.467173in}}%
\pgfpathlineto{\pgfqpoint{1.439155in}{2.456294in}}%
\pgfpathlineto{\pgfqpoint{1.454261in}{2.442325in}}%
\pgfpathlineto{\pgfqpoint{1.469367in}{2.441131in}}%
\pgfpathlineto{\pgfqpoint{1.484473in}{2.430376in}}%
\pgfpathlineto{\pgfqpoint{1.499579in}{2.424712in}}%
\pgfpathlineto{\pgfqpoint{1.514685in}{2.412578in}}%
\pgfpathlineto{\pgfqpoint{1.529791in}{2.409561in}}%
\pgfpathlineto{\pgfqpoint{1.544897in}{2.399681in}}%
\pgfpathlineto{\pgfqpoint{1.560003in}{2.396117in}}%
\pgfpathlineto{\pgfqpoint{1.575109in}{2.385620in}}%
\pgfpathlineto{\pgfqpoint{1.590215in}{2.382488in}}%
\pgfpathlineto{\pgfqpoint{1.605321in}{2.373239in}}%
\pgfpathlineto{\pgfqpoint{1.620427in}{2.370521in}}%
\pgfpathlineto{\pgfqpoint{1.635533in}{2.361240in}}%
\pgfpathlineto{\pgfqpoint{1.650639in}{2.358491in}}%
\pgfpathlineto{\pgfqpoint{1.665745in}{2.349853in}}%
\pgfpathlineto{\pgfqpoint{1.680851in}{2.347554in}}%
\pgfpathlineto{\pgfqpoint{1.695957in}{2.339143in}}%
\pgfpathlineto{\pgfqpoint{1.711063in}{2.336834in}}%
\pgfpathlineto{\pgfqpoint{1.726169in}{2.328784in}}%
\pgfpathlineto{\pgfqpoint{1.741275in}{2.326784in}}%
\pgfpathlineto{\pgfqpoint{1.756381in}{2.319015in}}%
\pgfpathlineto{\pgfqpoint{1.771487in}{2.317084in}}%
\pgfpathlineto{\pgfqpoint{1.786593in}{2.309563in}}%
\pgfpathlineto{\pgfqpoint{1.801699in}{2.307828in}}%
\pgfpathlineto{\pgfqpoint{1.816805in}{2.300564in}}%
\pgfpathlineto{\pgfqpoint{1.831911in}{2.298939in}}%
\pgfpathlineto{\pgfqpoint{1.847017in}{2.291877in}}%
\pgfpathlineto{\pgfqpoint{1.862123in}{2.290388in}}%
\pgfpathlineto{\pgfqpoint{1.877229in}{2.283540in}}%
\pgfpathlineto{\pgfqpoint{1.892335in}{2.282167in}}%
\pgfpathlineto{\pgfqpoint{1.907441in}{2.275496in}}%
\pgfpathlineto{\pgfqpoint{1.922547in}{2.274233in}}%
\pgfpathlineto{\pgfqpoint{1.937653in}{2.267738in}}%
\pgfpathlineto{\pgfqpoint{1.952759in}{2.266582in}}%
\pgfpathlineto{\pgfqpoint{1.967865in}{2.260244in}}%
\pgfpathlineto{\pgfqpoint{1.982971in}{2.259183in}}%
\pgfpathlineto{\pgfqpoint{1.998077in}{2.252993in}}%
\pgfpathlineto{\pgfqpoint{2.013183in}{2.252028in}}%
\pgfpathlineto{\pgfqpoint{2.028289in}{2.245975in}}%
\pgfpathlineto{\pgfqpoint{2.043395in}{2.245096in}}%
\pgfpathlineto{\pgfqpoint{2.058501in}{2.239172in}}%
\pgfpathlineto{\pgfqpoint{2.073607in}{2.238378in}}%
\pgfpathlineto{\pgfqpoint{2.088713in}{2.232573in}}%
\pgfpathlineto{\pgfqpoint{2.103819in}{2.231858in}}%
\pgfpathlineto{\pgfqpoint{2.118925in}{2.226165in}}%
\pgfpathlineto{\pgfqpoint{2.134031in}{2.225526in}}%
\pgfpathlineto{\pgfqpoint{2.149137in}{2.219938in}}%
\pgfpathlineto{\pgfqpoint{2.164243in}{2.219371in}}%
\pgfpathlineto{\pgfqpoint{2.179349in}{2.213882in}}%
\pgfpathlineto{\pgfqpoint{2.194455in}{2.213384in}}%
\pgfpathlineto{\pgfqpoint{2.209561in}{2.207988in}}%
\pgfpathlineto{\pgfqpoint{2.224667in}{2.207556in}}%
\pgfpathlineto{\pgfqpoint{2.239773in}{2.202247in}}%
\pgfpathlineto{\pgfqpoint{2.254879in}{2.201878in}}%
\pgfpathlineto{\pgfqpoint{2.269985in}{2.196652in}}%
\pgfpathlineto{\pgfqpoint{2.285091in}{2.196343in}}%
\pgfpathlineto{\pgfqpoint{2.300197in}{2.191195in}}%
\pgfpathlineto{\pgfqpoint{2.315303in}{2.190944in}}%
\pgfpathlineto{\pgfqpoint{2.330409in}{2.185870in}}%
\pgfpathlineto{\pgfqpoint{2.345515in}{2.185674in}}%
\pgfpathlineto{\pgfqpoint{2.360621in}{2.180671in}}%
\pgfpathlineto{\pgfqpoint{2.375727in}{2.180528in}}%
\pgfpathlineto{\pgfqpoint{2.390833in}{2.175591in}}%
\pgfpathlineto{\pgfqpoint{2.405939in}{2.175499in}}%
\pgfpathlineto{\pgfqpoint{2.421045in}{2.170626in}}%
\pgfpathlineto{\pgfqpoint{2.436151in}{2.170583in}}%
\pgfpathlineto{\pgfqpoint{2.451257in}{2.165770in}}%
\pgfpathlineto{\pgfqpoint{2.466363in}{2.165774in}}%
\pgfpathlineto{\pgfqpoint{2.481469in}{2.161019in}}%
\pgfpathlineto{\pgfqpoint{2.496575in}{2.161068in}}%
\pgfpathlineto{\pgfqpoint{2.511681in}{2.156368in}}%
\pgfpathlineto{\pgfqpoint{2.526787in}{2.156461in}}%
\pgfpathlineto{\pgfqpoint{2.541893in}{2.151813in}}%
\pgfpathlineto{\pgfqpoint{2.556999in}{2.151949in}}%
\pgfpathlineto{\pgfqpoint{2.572105in}{2.147350in}}%
\pgfpathlineto{\pgfqpoint{2.587211in}{2.147527in}}%
\pgfpathlineto{\pgfqpoint{2.602317in}{2.142976in}}%
\pgfpathlineto{\pgfqpoint{2.617423in}{2.143192in}}%
\pgfpathlineto{\pgfqpoint{2.632529in}{2.138687in}}%
\pgfpathlineto{\pgfqpoint{2.647635in}{2.138941in}}%
\pgfpathlineto{\pgfqpoint{2.662741in}{2.134480in}}%
\pgfpathlineto{\pgfqpoint{2.677847in}{2.134771in}}%
\pgfpathlineto{\pgfqpoint{2.692953in}{2.130352in}}%
\pgfpathlineto{\pgfqpoint{2.708059in}{2.130678in}}%
\pgfpathlineto{\pgfqpoint{2.723165in}{2.126300in}}%
\pgfpathlineto{\pgfqpoint{2.738271in}{2.126660in}}%
\pgfpathlineto{\pgfqpoint{2.753377in}{2.122321in}}%
\pgfpathlineto{\pgfqpoint{2.768483in}{2.122714in}}%
\pgfpathlineto{\pgfqpoint{2.783589in}{2.118412in}}%
\pgfpathlineto{\pgfqpoint{2.798695in}{2.118838in}}%
\pgfpathlineto{\pgfqpoint{2.813801in}{2.114572in}}%
\pgfpathlineto{\pgfqpoint{2.828907in}{2.115028in}}%
\pgfpathlineto{\pgfqpoint{2.844013in}{2.110798in}}%
\pgfpathlineto{\pgfqpoint{2.859119in}{2.111284in}}%
\pgfpathlineto{\pgfqpoint{2.874225in}{2.107087in}}%
\pgfpathlineto{\pgfqpoint{2.889331in}{2.107602in}}%
\pgfpathlineto{\pgfqpoint{2.904437in}{2.103437in}}%
\pgfpathlineto{\pgfqpoint{2.919543in}{2.103981in}}%
\pgfpathlineto{\pgfqpoint{2.934649in}{2.099847in}}%
\pgfpathlineto{\pgfqpoint{2.949755in}{2.100418in}}%
\pgfpathlineto{\pgfqpoint{2.964861in}{2.096315in}}%
\pgfpathlineto{\pgfqpoint{2.979967in}{2.096913in}}%
\pgfpathlineto{\pgfqpoint{2.995073in}{2.092838in}}%
\pgfpathlineto{\pgfqpoint{3.010179in}{2.093462in}}%
\pgfpathlineto{\pgfqpoint{3.025285in}{2.089416in}}%
\pgfpathlineto{\pgfqpoint{3.040391in}{2.090064in}}%
\pgfpathlineto{\pgfqpoint{3.055497in}{2.086046in}}%
\pgfpathlineto{\pgfqpoint{3.070603in}{2.086718in}}%
\pgfpathlineto{\pgfqpoint{3.085709in}{2.082726in}}%
\pgfpathlineto{\pgfqpoint{3.100815in}{2.083423in}}%
\pgfpathlineto{\pgfqpoint{3.115921in}{2.079456in}}%
\pgfpathlineto{\pgfqpoint{3.131027in}{2.080175in}}%
\pgfpathlineto{\pgfqpoint{3.146133in}{2.076234in}}%
\pgfpathlineto{\pgfqpoint{3.161239in}{2.076976in}}%
\pgfpathlineto{\pgfqpoint{3.176345in}{2.073058in}}%
\pgfpathlineto{\pgfqpoint{3.191451in}{2.073822in}}%
\pgfpathlineto{\pgfqpoint{3.206557in}{2.069928in}}%
\pgfpathlineto{\pgfqpoint{3.221663in}{2.070712in}}%
\pgfpathlineto{\pgfqpoint{3.236769in}{2.066841in}}%
\pgfpathlineto{\pgfqpoint{3.251875in}{2.067646in}}%
\pgfpathlineto{\pgfqpoint{3.266981in}{2.063797in}}%
\pgfpathlineto{\pgfqpoint{3.282087in}{2.064622in}}%
\pgfpathlineto{\pgfqpoint{3.297193in}{2.060794in}}%
\pgfpathlineto{\pgfqpoint{3.312299in}{2.061639in}}%
\pgfpathlineto{\pgfqpoint{3.327405in}{2.057832in}}%
\pgfpathlineto{\pgfqpoint{3.342511in}{2.058696in}}%
\pgfpathlineto{\pgfqpoint{3.357617in}{2.054909in}}%
\pgfpathlineto{\pgfqpoint{3.372723in}{2.055791in}}%
\pgfpathlineto{\pgfqpoint{3.387829in}{2.052025in}}%
\pgfpathlineto{\pgfqpoint{3.402935in}{2.052925in}}%
\pgfpathlineto{\pgfqpoint{3.418041in}{2.049178in}}%
\pgfpathlineto{\pgfqpoint{3.433147in}{2.050095in}}%
\pgfpathlineto{\pgfqpoint{3.448253in}{2.046367in}}%
\pgfpathlineto{\pgfqpoint{3.463359in}{2.047301in}}%
\pgfpathlineto{\pgfqpoint{3.478465in}{2.043591in}}%
\pgfpathlineto{\pgfqpoint{3.493571in}{2.044543in}}%
\pgfpathlineto{\pgfqpoint{3.508677in}{2.040850in}}%
\pgfpathlineto{\pgfqpoint{3.523783in}{2.041818in}}%
\pgfpathlineto{\pgfqpoint{3.538889in}{2.038143in}}%
\pgfpathlineto{\pgfqpoint{3.553995in}{2.039127in}}%
\pgfpathlineto{\pgfqpoint{3.569101in}{2.035469in}}%
\pgfpathlineto{\pgfqpoint{3.584207in}{2.036468in}}%
\pgfpathlineto{\pgfqpoint{3.599313in}{2.032827in}}%
\pgfpathlineto{\pgfqpoint{3.614419in}{2.033841in}}%
\pgfpathlineto{\pgfqpoint{3.629525in}{2.030216in}}%
\pgfpathlineto{\pgfqpoint{3.644631in}{2.031245in}}%
\pgfpathlineto{\pgfqpoint{3.659737in}{2.027636in}}%
\pgfpathlineto{\pgfqpoint{3.674843in}{2.028679in}}%
\pgfpathlineto{\pgfqpoint{3.689949in}{2.025085in}}%
\pgfpathlineto{\pgfqpoint{3.705055in}{2.026143in}}%
\pgfpathlineto{\pgfqpoint{3.720161in}{2.022564in}}%
\pgfpathlineto{\pgfqpoint{3.735267in}{2.023636in}}%
\pgfpathlineto{\pgfqpoint{3.750373in}{2.020071in}}%
\pgfpathlineto{\pgfqpoint{3.765479in}{2.021157in}}%
\pgfpathlineto{\pgfqpoint{3.780585in}{2.017607in}}%
\pgfpathlineto{\pgfqpoint{3.795691in}{2.018705in}}%
\pgfpathlineto{\pgfqpoint{3.810797in}{2.015169in}}%
\pgfpathlineto{\pgfqpoint{3.825903in}{2.016281in}}%
\pgfpathlineto{\pgfqpoint{3.841009in}{2.012759in}}%
\pgfpathlineto{\pgfqpoint{3.856114in}{2.013883in}}%
\pgfpathlineto{\pgfqpoint{3.871220in}{2.010374in}}%
\pgfpathlineto{\pgfqpoint{3.886326in}{2.011510in}}%
\pgfpathlineto{\pgfqpoint{3.901432in}{2.008015in}}%
\pgfpathlineto{\pgfqpoint{3.916538in}{2.009163in}}%
\pgfpathlineto{\pgfqpoint{3.931644in}{2.005681in}}%
\pgfpathlineto{\pgfqpoint{3.946750in}{2.006841in}}%
\pgfpathlineto{\pgfqpoint{3.961856in}{2.003371in}}%
\pgfpathlineto{\pgfqpoint{3.976962in}{2.004543in}}%
\pgfpathlineto{\pgfqpoint{3.992068in}{2.001086in}}%
\pgfpathlineto{\pgfqpoint{4.007174in}{2.002269in}}%
\pgfpathlineto{\pgfqpoint{4.022280in}{1.998823in}}%
\pgfpathlineto{\pgfqpoint{4.037386in}{2.000018in}}%
\pgfpathlineto{\pgfqpoint{4.052492in}{1.996584in}}%
\pgfpathlineto{\pgfqpoint{4.067598in}{1.997790in}}%
\pgfpathlineto{\pgfqpoint{4.082704in}{1.994368in}}%
\pgfpathlineto{\pgfqpoint{4.097810in}{1.995584in}}%
\pgfpathlineto{\pgfqpoint{4.112916in}{1.992173in}}%
\pgfpathlineto{\pgfqpoint{4.128022in}{1.993400in}}%
\pgfpathlineto{\pgfqpoint{4.143128in}{1.990000in}}%
\pgfpathlineto{\pgfqpoint{4.158234in}{1.991238in}}%
\pgfpathlineto{\pgfqpoint{4.173340in}{1.987849in}}%
\pgfpathlineto{\pgfqpoint{4.188446in}{1.989096in}}%
\pgfpathlineto{\pgfqpoint{4.203552in}{1.985718in}}%
\pgfpathlineto{\pgfqpoint{4.218658in}{1.986976in}}%
\pgfpathlineto{\pgfqpoint{4.233764in}{1.983608in}}%
\pgfpathlineto{\pgfqpoint{4.248870in}{1.984875in}}%
\pgfpathlineto{\pgfqpoint{4.263976in}{1.981518in}}%
\pgfpathlineto{\pgfqpoint{4.279082in}{1.982794in}}%
\pgfpathlineto{\pgfqpoint{4.294188in}{1.979447in}}%
\pgfpathlineto{\pgfqpoint{4.309294in}{1.980733in}}%
\pgfpathlineto{\pgfqpoint{4.324400in}{1.977396in}}%
\pgfpathlineto{\pgfqpoint{4.339506in}{1.978691in}}%
\pgfpathlineto{\pgfqpoint{4.354612in}{1.975363in}}%
\pgfpathlineto{\pgfqpoint{4.369718in}{1.976667in}}%
\pgfpathlineto{\pgfqpoint{4.384824in}{1.973349in}}%
\pgfpathlineto{\pgfqpoint{4.399930in}{1.974663in}}%
\pgfpathlineto{\pgfqpoint{4.415036in}{1.971354in}}%
\pgfpathlineto{\pgfqpoint{4.430142in}{1.972676in}}%
\pgfpathlineto{\pgfqpoint{4.445248in}{1.969376in}}%
\pgfpathlineto{\pgfqpoint{4.460354in}{1.970707in}}%
\pgfpathlineto{\pgfqpoint{4.475460in}{1.967416in}}%
\pgfpathlineto{\pgfqpoint{4.490566in}{1.968755in}}%
\pgfpathlineto{\pgfqpoint{4.505672in}{1.965474in}}%
\pgfpathlineto{\pgfqpoint{4.520778in}{1.966821in}}%
\pgfpathlineto{\pgfqpoint{4.535884in}{1.963548in}}%
\pgfpathlineto{\pgfqpoint{4.550990in}{1.964903in}}%
\pgfpathlineto{\pgfqpoint{4.566096in}{1.961639in}}%
\pgfpathlineto{\pgfqpoint{4.581202in}{1.963002in}}%
\pgfpathlineto{\pgfqpoint{4.596308in}{1.959746in}}%
\pgfpathlineto{\pgfqpoint{4.611414in}{1.961117in}}%
\pgfpathlineto{\pgfqpoint{4.626520in}{1.957870in}}%
\pgfpathlineto{\pgfqpoint{4.641626in}{1.959248in}}%
\pgfpathlineto{\pgfqpoint{4.656732in}{1.956009in}}%
\pgfpathlineto{\pgfqpoint{4.671838in}{1.957395in}}%
\pgfpathlineto{\pgfqpoint{4.686944in}{1.954164in}}%
\pgfpathlineto{\pgfqpoint{4.702050in}{1.955558in}}%
\pgfpathlineto{\pgfqpoint{4.717156in}{1.952334in}}%
\pgfpathlineto{\pgfqpoint{4.732262in}{1.953735in}}%
\pgfpathlineto{\pgfqpoint{4.747368in}{1.950520in}}%
\pgfpathlineto{\pgfqpoint{4.762474in}{1.951928in}}%
\pgfpathlineto{\pgfqpoint{4.777580in}{1.948720in}}%
\pgfpathlineto{\pgfqpoint{4.792686in}{1.950135in}}%
\pgfpathlineto{\pgfqpoint{4.807792in}{1.946935in}}%
\pgfpathlineto{\pgfqpoint{4.822898in}{1.948357in}}%
\pgfpathlineto{\pgfqpoint{4.838004in}{1.945164in}}%
\pgfpathlineto{\pgfqpoint{4.853110in}{1.946593in}}%
\pgfpathlineto{\pgfqpoint{4.868216in}{1.943407in}}%
\pgfpathlineto{\pgfqpoint{4.883322in}{1.944843in}}%
\pgfpathlineto{\pgfqpoint{4.898428in}{1.941664in}}%
\pgfpathlineto{\pgfqpoint{4.913534in}{1.943107in}}%
\pgfpathlineto{\pgfqpoint{4.928640in}{1.939935in}}%
\pgfpathlineto{\pgfqpoint{4.943746in}{1.941385in}}%
\pgfpathlineto{\pgfqpoint{4.958852in}{1.938220in}}%
\pgfpathlineto{\pgfqpoint{4.973958in}{1.939675in}}%
\pgfpathlineto{\pgfqpoint{4.989064in}{1.936517in}}%
\pgfpathlineto{\pgfqpoint{5.004170in}{1.937979in}}%
\pgfpathlineto{\pgfqpoint{5.019276in}{1.934828in}}%
\pgfpathlineto{\pgfqpoint{5.034382in}{1.936296in}}%
\pgfpathlineto{\pgfqpoint{5.049488in}{1.933152in}}%
\pgfpathlineto{\pgfqpoint{5.064594in}{1.934626in}}%
\pgfpathlineto{\pgfqpoint{5.079700in}{1.931488in}}%
\pgfpathlineto{\pgfqpoint{5.094806in}{1.932968in}}%
\pgfpathlineto{\pgfqpoint{5.109912in}{1.929837in}}%
\pgfpathlineto{\pgfqpoint{5.125018in}{1.931323in}}%
\pgfpathlineto{\pgfqpoint{5.140124in}{1.928198in}}%
\pgfpathlineto{\pgfqpoint{5.155230in}{1.929690in}}%
\pgfpathlineto{\pgfqpoint{5.170336in}{1.926571in}}%
\pgfpathlineto{\pgfqpoint{5.185442in}{1.928069in}}%
\pgfpathlineto{\pgfqpoint{5.200548in}{1.924956in}}%
\pgfpathlineto{\pgfqpoint{5.215654in}{1.926460in}}%
\pgfpathlineto{\pgfqpoint{5.230760in}{1.923353in}}%
\pgfpathlineto{\pgfqpoint{5.245866in}{1.924862in}}%
\pgfpathlineto{\pgfqpoint{5.260972in}{1.921761in}}%
\pgfpathlineto{\pgfqpoint{5.276078in}{1.923276in}}%
\pgfpathlineto{\pgfqpoint{5.291184in}{1.920181in}}%
\pgfpathlineto{\pgfqpoint{5.306290in}{1.921701in}}%
\pgfpathlineto{\pgfqpoint{5.321396in}{1.918612in}}%
\pgfpathlineto{\pgfqpoint{5.336502in}{1.920138in}}%
\pgfpathlineto{\pgfqpoint{5.351608in}{1.917054in}}%
\pgfpathlineto{\pgfqpoint{5.366714in}{1.918586in}}%
\pgfpathlineto{\pgfqpoint{5.381820in}{1.915507in}}%
\pgfpathlineto{\pgfqpoint{5.396926in}{1.917044in}}%
\pgfpathlineto{\pgfqpoint{5.412032in}{1.913971in}}%
\pgfpathlineto{\pgfqpoint{5.427138in}{1.915513in}}%
\pgfpathlineto{\pgfqpoint{5.442244in}{1.912446in}}%
\pgfpathlineto{\pgfqpoint{5.457350in}{1.913993in}}%
\pgfpathlineto{\pgfqpoint{5.472456in}{1.910931in}}%
\pgfpathlineto{\pgfqpoint{5.487562in}{1.912483in}}%
\pgfpathlineto{\pgfqpoint{5.502668in}{1.909426in}}%
\pgfpathlineto{\pgfqpoint{5.517774in}{1.910983in}}%
\pgfpathlineto{\pgfqpoint{5.532880in}{1.907932in}}%
\pgfpathlineto{\pgfqpoint{5.547986in}{1.909494in}}%
\pgfpathlineto{\pgfqpoint{5.563092in}{1.906448in}}%
\pgfpathlineto{\pgfqpoint{5.578198in}{1.908014in}}%
\pgfpathlineto{\pgfqpoint{5.593304in}{1.904974in}}%
\pgfpathlineto{\pgfqpoint{5.608410in}{1.906545in}}%
\pgfpathlineto{\pgfqpoint{5.608410in}{1.906545in}}%
\pgfusepath{stroke}%
\end{pgfscope}%
\begin{pgfscope}%
\pgfsetrectcap%
\pgfsetmiterjoin%
\pgfsetlinewidth{1.254687pt}%
\definecolor{currentstroke}{rgb}{0.150000,0.150000,0.150000}%
\pgfsetstrokecolor{currentstroke}%
\pgfsetdash{}{0pt}%
\pgfpathmoveto{\pgfqpoint{0.850021in}{0.661649in}}%
\pgfpathlineto{\pgfqpoint{0.850021in}{3.225039in}}%
\pgfusepath{stroke}%
\end{pgfscope}%
\begin{pgfscope}%
\pgfsetrectcap%
\pgfsetmiterjoin%
\pgfsetlinewidth{1.254687pt}%
\definecolor{currentstroke}{rgb}{0.150000,0.150000,0.150000}%
\pgfsetstrokecolor{currentstroke}%
\pgfsetdash{}{0pt}%
\pgfpathmoveto{\pgfqpoint{5.835000in}{0.661649in}}%
\pgfpathlineto{\pgfqpoint{5.835000in}{3.225039in}}%
\pgfusepath{stroke}%
\end{pgfscope}%
\begin{pgfscope}%
\pgfsetrectcap%
\pgfsetmiterjoin%
\pgfsetlinewidth{1.254687pt}%
\definecolor{currentstroke}{rgb}{0.150000,0.150000,0.150000}%
\pgfsetstrokecolor{currentstroke}%
\pgfsetdash{}{0pt}%
\pgfpathmoveto{\pgfqpoint{0.850021in}{0.661649in}}%
\pgfpathlineto{\pgfqpoint{5.835000in}{0.661649in}}%
\pgfusepath{stroke}%
\end{pgfscope}%
\begin{pgfscope}%
\pgfsetrectcap%
\pgfsetmiterjoin%
\pgfsetlinewidth{1.254687pt}%
\definecolor{currentstroke}{rgb}{0.150000,0.150000,0.150000}%
\pgfsetstrokecolor{currentstroke}%
\pgfsetdash{}{0pt}%
\pgfpathmoveto{\pgfqpoint{0.850021in}{3.225039in}}%
\pgfpathlineto{\pgfqpoint{5.835000in}{3.225039in}}%
\pgfusepath{stroke}%
\end{pgfscope}%
\begin{pgfscope}%
\definecolor{textcolor}{rgb}{0.150000,0.150000,0.150000}%
\pgfsetstrokecolor{textcolor}%
\pgfsetfillcolor{textcolor}%
\pgftext[x=3.342511in,y=3.308372in,,base]{\color{textcolor}{\fontsize{12.000000}{14.400000}\selectfont\catcode`\^=\active\def^{\ifmmode\sp\else\^{}\fi}\catcode`\%=\active\def
\end{pgfscope}%
\begin{pgfscope}%
\pgfsetbuttcap%
\pgfsetmiterjoin%
\definecolor{currentfill}{rgb}{1.000000,1.000000,1.000000}%
\pgfsetfillcolor{currentfill}%
\pgfsetfillopacity{0.900000}%
\pgfsetlinewidth{1.003750pt}%
\definecolor{currentstroke}{rgb}{0.800000,0.800000,0.800000}%
\pgfsetstrokecolor{currentstroke}%
\pgfsetstrokeopacity{0.900000}%
\pgfsetdash{}{0pt}%
\pgfpathmoveto{\pgfqpoint{3.909322in}{2.301382in}}%
\pgfpathlineto{\pgfqpoint{5.752361in}{2.301382in}}%
\pgfpathquadraticcurveto{\pgfqpoint{5.775972in}{2.301382in}}{\pgfqpoint{5.775972in}{2.324993in}}%
\pgfpathlineto{\pgfqpoint{5.775972in}{3.142400in}}%
\pgfpathquadraticcurveto{\pgfqpoint{5.775972in}{3.166011in}}{\pgfqpoint{5.752361in}{3.166011in}}%
\pgfpathlineto{\pgfqpoint{3.909322in}{3.166011in}}%
\pgfpathquadraticcurveto{\pgfqpoint{3.885711in}{3.166011in}}{\pgfqpoint{3.885711in}{3.142400in}}%
\pgfpathlineto{\pgfqpoint{3.885711in}{2.324993in}}%
\pgfpathquadraticcurveto{\pgfqpoint{3.885711in}{2.301382in}}{\pgfqpoint{3.909322in}{2.301382in}}%
\pgfpathlineto{\pgfqpoint{3.909322in}{2.301382in}}%
\pgfpathclose%
\pgfusepath{stroke,fill}%
\end{pgfscope}%
\begin{pgfscope}%
\pgfsetroundcap%
\pgfsetroundjoin%
\pgfsetlinewidth{1.806750pt}%
\definecolor{currentstroke}{rgb}{0.121569,0.466667,0.705882}%
\pgfsetstrokecolor{currentstroke}%
\pgfsetdash{}{0pt}%
\pgfpathmoveto{\pgfqpoint{3.932934in}{3.070414in}}%
\pgfpathlineto{\pgfqpoint{4.050989in}{3.070414in}}%
\pgfpathlineto{\pgfqpoint{4.169045in}{3.070414in}}%
\pgfusepath{stroke}%
\end{pgfscope}%
\begin{pgfscope}%
\definecolor{textcolor}{rgb}{0.150000,0.150000,0.150000}%
\pgfsetstrokecolor{textcolor}%
\pgfsetfillcolor{textcolor}%
\pgftext[x=4.263489in,y=3.029094in,left,base]{\color{textcolor}{\fontsize{8.500000}{10.200000}\selectfont\catcode`\^=\active\def^{\ifmmode\sp\else\^{}\fi}\catcode`\%=\active\def
\end{pgfscope}%
\begin{pgfscope}%
\pgfsetbuttcap%
\pgfsetroundjoin%
\pgfsetlinewidth{1.806750pt}%
\definecolor{currentstroke}{rgb}{0.839216,0.152941,0.156863}%
\pgfsetstrokecolor{currentstroke}%
\pgfsetdash{{6.660000pt}{2.880000pt}}{0.000000pt}%
\pgfpathmoveto{\pgfqpoint{3.932934in}{2.895464in}}%
\pgfpathlineto{\pgfqpoint{4.050989in}{2.895464in}}%
\pgfpathlineto{\pgfqpoint{4.169045in}{2.895464in}}%
\pgfusepath{stroke}%
\end{pgfscope}%
\begin{pgfscope}%
\definecolor{textcolor}{rgb}{0.150000,0.150000,0.150000}%
\pgfsetstrokecolor{textcolor}%
\pgfsetfillcolor{textcolor}%
\pgftext[x=4.263489in,y=2.854144in,left,base]{\color{textcolor}{\fontsize{8.500000}{10.200000}\selectfont\catcode`\^=\active\def^{\ifmmode\sp\else\^{}\fi}\catcode`\%=\active\def
\end{pgfscope}%
\begin{pgfscope}%
\pgfsetbuttcap%
\pgfsetroundjoin%
\pgfsetlinewidth{1.806750pt}%
\definecolor{currentstroke}{rgb}{0.172549,0.627451,0.172549}%
\pgfsetstrokecolor{currentstroke}%
\pgfsetdash{{11.520000pt}{2.880000pt}{1.800000pt}{2.880000pt}}{0.000000pt}%
\pgfpathmoveto{\pgfqpoint{3.932934in}{2.720513in}}%
\pgfpathlineto{\pgfqpoint{4.050989in}{2.720513in}}%
\pgfpathlineto{\pgfqpoint{4.169045in}{2.720513in}}%
\pgfusepath{stroke}%
\end{pgfscope}%
\begin{pgfscope}%
\definecolor{textcolor}{rgb}{0.150000,0.150000,0.150000}%
\pgfsetstrokecolor{textcolor}%
\pgfsetfillcolor{textcolor}%
\pgftext[x=4.263489in,y=2.679194in,left,base]{\color{textcolor}{\fontsize{8.500000}{10.200000}\selectfont\catcode`\^=\active\def^{\ifmmode\sp\else\^{}\fi}\catcode`\%=\active\def
\end{pgfscope}%
\begin{pgfscope}%
\pgfsetbuttcap%
\pgfsetroundjoin%
\pgfsetlinewidth{1.806750pt}%
\definecolor{currentstroke}{rgb}{0.580392,0.403922,0.741176}%
\pgfsetstrokecolor{currentstroke}%
\pgfsetdash{{1.800000pt}{2.970000pt}}{0.000000pt}%
\pgfpathmoveto{\pgfqpoint{3.932934in}{2.484733in}}%
\pgfpathlineto{\pgfqpoint{4.050989in}{2.484733in}}%
\pgfpathlineto{\pgfqpoint{4.169045in}{2.484733in}}%
\pgfusepath{stroke}%
\end{pgfscope}%
\begin{pgfscope}%
\definecolor{textcolor}{rgb}{0.150000,0.150000,0.150000}%
\pgfsetstrokecolor{textcolor}%
\pgfsetfillcolor{textcolor}%
\pgftext[x=4.263489in,y=2.443413in,left,base]{\color{textcolor}{\fontsize{8.500000}{10.200000}\selectfont\catcode`\^=\active\def^{\ifmmode\sp\else\^{}\fi}\catcode`\%=\active\def
\end{pgfscope}%
\end{pgfpicture}%
\makeatother%
\endgroup%